\documentclass[11pt,reqno]{amsart}
\usepackage[a4paper,margin=25mm]{geometry}
\usepackage{amsmath,amssymb,amsthm,mathtools}
\usepackage{enumerate}
\usepackage{url}
\usepackage{xcolor}
\usepackage[hidelinks]{hyperref}

\newcommand{\Cc}{\mathbb{C}}
\newcommand{\Ff}{\mathbb{F}}
\newcommand{\Qq}{\mathbb{Q}}
\newcommand{\Rr}{\mathbb{R}}
\newcommand{\Zz}{\mathbb{Z}}
\newcommand{\Cay}{\operatorname{Cay}}
\newcommand{\supp}{\operatorname{supp}}
\newcommand{\trdeg}{\operatorname{trdeg}}
\newcommand{\Span}{\operatorname{Span}}
\newcommand{\ord}{\operatorname{ord}}
\newcommand{\Spec}{\operatorname{Spec}}
\newcommand{\Tr}{\operatorname{Tr}}
\newcommand{\Gal}{\operatorname{Gal}}

\theoremstyle{plain}
\newtheorem{thm}{Theorem}[section]
\newtheorem{lem}[thm]{Lemma}
\newtheorem{prop}[thm]{Proposition}

\theoremstyle{definition}

\theoremstyle{plain}

\title[Uniform mixing and roots of unity on Cayley graphs]{Uniform mixing and the root-of-unity conjecture on Cayley graphs}

\author{Xiwang Cao}
\address{School of Mathematics, Nanjing University of Aeronautics and Astronautics, Nanjing 211106, China}
\address{Key Laboratory of Mathematical Modelling and High Performance Computing of Air Vehicles, MIIT, Nanjing 211106, China}
\email{xwcao@nuaa.edu.cn}

\author{Gaojun Luo}
\address{School of Mathematics, Nanjing University of Aeronautics and Astronautics, Nanjing 211106, China}
\address{Key Laboratory of Mathematical Modelling and High Performance Computing of Air Vehicles, MIIT, Nanjing 211106, China}
\email{gaojun\_luo@nuaa.edu.cn}

\date{}

\begin{document}

\begin{abstract}
We study instantaneous uniform mixing of continuous-time quantum walks on finite graphs and the root-of-unity conjecture, which asserts that every uniform mixing time $t$ of a regular graph satisfies $t/\pi\in\Qq$. We prove that $t$ is transcendental for every graph on at least two vertices and that $e^{it}$ is an algebraic unit for every normal integral Cayley graph. Moreover, we prove that $t/\pi\in\Qq$ holds for all regular bipartite graphs, all strongly regular graphs, and all nonnegative integer-weighted subgroup spreads on abelian groups of order $q^2$. In contrast, we construct signed integer-weighted spreads on $\Ff_5^2$ and $\Ff_3^2$ with integral spectra that admit uniform mixing at algebraic units $e^{it}$ of infinite multiplicative order. Using Schanuel's theorem together with cyclotomic and $p$-adic Fourier methods, we classify all uniformly mixing simple Cayley graphs of prime-square order $p^2$; up to isomorphism, the only examples are $C_4$, $K_4$, and $K_3\mathbin{\square}K_3$. Finally, let $G$ be a finite abelian group of order $n$ and exponent $E$ whose Sylow $p$-subgroup has a unique largest cyclic factor of order $p^a\ge 4$. We show that no simple Cayley graph on $G$ admits uniform mixing when $p^a>4$, that uniform mixing forces $e^{2it|T|}=-1$ when $p^a=4$, and that uniform mixing on $G$ implies $E^2\le 12n$.
\end{abstract}

\maketitle

\section{Introduction}\label{sec:intro}

Let $X$ be a finite simple undirected graph on $n\ge 2$ vertices with adjacency matrix $A$. Farhi and Gutmann \cite{FG} introduced the continuous-time quantum walk on $X$ as a quantum analogue of a continuous-time Markov chain. At time $t\in\Rr$, the transition matrix of the walk is the unitary matrix
\begin{equation}\label{eq:walk-def}
  U(t)=\exp(itA).
\end{equation}
The graph $X$ is said to admit \emph{instantaneous uniform mixing} (or simply \emph{uniform mixing}) at time $t$ if
\begin{equation}\label{eq:flat-def}
  |U(t)_{uv}|=\frac{1}{\sqrt{n}}~~\mbox{for all }u,v\in V(X).
\end{equation}
Equivalently, $\sqrt{n}\,U(t)$ is a symmetric complex Hadamard matrix \cite{Chan}. Since $U(0)=I_n$ and $U(t)$ is block-diagonal when $X$ is disconnected, any graph admitting uniform mixing is connected and satisfies $t\neq 0$.

Determining which graphs admit uniform mixing is a basic problem in algebraic graph theory. Moore and Russell \cite{MR} proved that the hypercube $Q_d=K_2^{\square d}$ admits uniform mixing at $t=\pi/4$, while among complete graphs $K_n$ only $K_2$, $K_3$, and $K_4$ have this property. Uniform mixing has been studied for association schemes and strongly regular graphs in \cite{Chan,GMR,Mullin}, for Cayley graphs over symmetric, dihedral, and abelian groups in \cite{Cao,GZ,Zhu}, and for circulant graphs and cycles in \cite{ACK,Balani,CL,CZ}. We also refer to the surveys of Coutinho and Godsil \cite{CG} and Coutinho and Guo \cite{CGuo} for related problems. In all known unweighted regular examples, every uniform mixing time $t$ is a rational multiple of $\pi$. Motivated by a question of Mullin \cite{Mullin}, Zhu \cite[Conjecture~8.3.2]{Zhu} conjectured that if a regular graph admits uniform mixing at time $t$, then $e^{it}$ is a root of unity, or equivalently $t/\pi\in\Qq$. We call this conjecture the \emph{root-of-unity conjecture}. To the best of our knowledge, the root-of-unity conjecture remains open in general, even for integral abelian Cayley graphs.

Let $G$ be a finite group with identity $1_G$, and let $S\subseteq G\setminus\{1_G\}$ be an inverse-closed subset, that is, $S=S^{-1}$. The Cayley graph $\Cay(G,S)$ has vertex set $G$, where two vertices $g$ and $h$ are adjacent if and only if $g^{-1}h\in S$. We say that $\Cay(G,S)$ is \emph{normal} if $S$ is a union of conjugacy classes of $G$. In particular, every Cayley graph over an abelian group is normal. A graph is called \emph{integral} if all eigenvalues of its adjacency matrix are integers. The \emph{spectral rank} of $X$ is the dimension over $\Qq$ of the rational vector space spanned by all eigenvalues of $A$. If $X$ is connected and $k$-regular, then $k$ is a positive integer eigenvalue of $A$ and all eigenvalues of $A$ are algebraic integers. Hence the spectral rank of $X$ equals one if and only if $X$ is integral.

In this paper, we study the root-of-unity conjecture for regular graphs and Cayley graphs. The main results are stated below.

\begin{thm}\label{thm:basic}
Let $X$ be a simple graph on $n\ge 2$ vertices that admits uniform mixing at time $t$. Then $t$ is transcendental. Suppose further that $X$ is regular and integral, and that every real orthogonal spectral projector $E_\lambda$ of $A$ satisfies $nE_\lambda\in\Zz^{n\times n}$. Then $e^{it}$ is an algebraic unit, and $t/\pi$ is either rational or transcendental. In particular, this holds for every normal integral Cayley graph.
\end{thm}

We next verify the root-of-unity conjecture for all regular bipartite graphs and all strongly regular graphs, without assuming integrality or a Cayley structure. Mullin \cite{Mullin} proved that every uniformly mixing bipartite abelian Cayley graph is integral, and Godsil, Mullin, and Roy \cite{GMR} classified uniformly mixing strongly regular graphs using association schemes. Here we give self-contained arithmetic proofs of both results, together with an explicit description of all uniform mixing times. In Theorem~\ref{thm:srg}, complete graphs are included by convention, and $k>r>s$ denote the distinct eigenvalues of a connected noncomplete strongly regular graph.

\begin{thm}\label{thm:bip}
Every regular bipartite graph admitting uniform mixing is integral, and every uniform mixing time $t$ satisfies $t/\pi\in\Qq$.
\end{thm}

\begin{thm}\label{thm:srg}
Every strongly regular graph admitting uniform mixing is integral, and every uniform mixing time $t$ satisfies $t/\pi\in\Qq$. Put $x=e^{it}$. A strongly regular graph admits uniform mixing at time $t$ if and only if it belongs to one of the following three families:
\begin{enumerate}[\upshape (1)]
  \item $K_2$, $K_4$, or $C_4$, with $x^4=-1$;
  \item $K_3$ or $K_3\mathbin{\square}K_3$, where $K_3\mathbin{\square}K_3$ is the unique strongly regular graph with parameters $(9,4,1,2)$, with $x^3$ a primitive cube root of unity;
  \item a strongly regular graph in the regular Hadamard family with parameters
  \[
    n=4j^2,~~ r-s=2j,~~ r\in\{j-1,j\},~~\mbox{and}~~ k-r\in\{2j(j-1),2j^2\}
  \]
  for an even integer $j\ge 2$, with $x^{2j}=-1$.
\end{enumerate}
\end{thm}

In case~(3) of Theorem~\ref{thm:srg}, let $J_n$ denote the $n\times n$ all-ones matrix. When $r=j$, the matrix $J_n-2A$ is a regular symmetric Hadamard matrix with constant diagonal. When $r=j-1$, the matrix $J_n-2(A+I_n)$ has the same property.

We also consider integer-weighted Cayley matrices arising from subgroup spreads. Let $q\ge 2$ be an integer and let $G$ be an abelian group of order $q^2$, written additively. A \emph{spread} in $G$ is a family of $q+1$ subgroups $H_1,\dots,H_{q+1}$ of order $q$ such that $H_1\setminus\{0\},\dots,H_{q+1}\setminus\{0\}$ partition $G\setminus\{0\}$. Assigning an integer weight $w_i\in\Zz$ to each $H_i\setminus\{0\}$ and setting $w(0)=0$ defines a symmetric integer matrix $A_w$ by $(A_w)_{uv}=w(v-u)$, for which uniform mixing is defined by \eqref{eq:walk-def} and \eqref{eq:flat-def}. The following theorem shows that nonnegative weights always yield $t/\pi\in\Qq$, whereas negative weights allow uniform mixing at algebraic units of infinite order.

\begin{thm}\label{thm:spread}
Let $H_1,\dots,H_{q+1}$ be a spread in an abelian group of order $q^2\ge 4$.
\begin{enumerate}[\upshape (1)]
  \item For any nonnegative integer weights $w_1,\dots,w_{q+1}\in\Zz_{\ge 0}$, every uniform mixing time $t$ satisfies $t/\pi\in\Qq$.
  \item On the $p+1$ lines of $\Ff_p^2$ through $0$, define the reciprocal polynomials
  \[
    P_1(Z)=Z^6+Z^5+Z^3+Z+1 ~~\mbox{and}~~ P_3(Z)=Z^8+Z^5-Z^4+Z^3+1.
  \]
  The signed line weights $(4,4,2,-1,-1,-2)$ on $\Ff_5^2$ admit uniform mixing whenever $P_1(e^{5it})=0$, and the signed line weights $(7,5,-1,-2)$ on $\Ff_3^2$ admit uniform mixing whenever $P_3(e^{3it})=0$. Both $P_1$ and $P_3$ are irreducible over $\Qq$ and have roots on the unit circle as well as roots outside the unit circle. Consequently, such real mixing times $t$ exist, and the phases $e^{it}$ are algebraic units of infinite multiplicative order. Moreover, both matrices have integral spectra, invariance under all nonzero scalar multipliers in $\Ff_p^\times$, and a simple strict maximum eigenvalue at the trivial character.
\end{enumerate}
\end{thm}

Theorem~\ref{thm:spread}(2) shows that integrality of the spectrum, multiplier invariance, and simplicity of the largest eigenvalue do not suffice on their own to force $t/\pi\in\Qq$. Any proof of the root-of-unity conjecture for integral abelian Cayley graphs must make essential use of the nonnegativity of the adjacency weights.

The proofs of Theorems~\ref{thm:basic}--\ref{thm:spread} use only classical results from algebraic and transcendental number theory. To handle nonintegral simple Cayley graphs of arbitrary spectral rank in Theorems~\ref{thm:square} and~\ref{thm:unique}, we follow Cao and Luo \cite{CL} and apply Schanuel's transcendence degree theorem for complex exponentials \cite{Lang,OpenAI}. A complete Lean~4 formalization of Schanuel's theorem was recently verified independently against Mathlib by Sutherland \cite{Sutherland}, depending only on Lean's three standard axioms. Note that independent machine verification of a formalized proof and journal peer review of the accompanying paper are distinct processes.

\begin{thm}\label{thm:square}
Let $p$ be a prime and let $G$ be a group of order $p^2$. A simple Cayley graph on $G$ admits uniform mixing at time $t$ if and only if it is isomorphic to one of the following graphs:
\begin{enumerate}[\upshape (1)]
  \item $C_4$ or $K_4$, with $e^{4it}=-1$;
  \item $K_3\mathbin{\square}K_3$, with $e^{3it}$ a primitive cube root of unity.
\end{enumerate}
In particular, every uniformly mixing simple Cayley graph of order $p^2$ is integral and satisfies $t/\pi\in\Qq$.
\end{thm}

For an integer $m\ge 2$, write $\Zz_m=\Zz/m\Zz$. Let $G$ be a finite abelian group and let $G_p$ be its Sylow $p$-subgroup. We say that $G_p$ has a \emph{unique largest cyclic factor} of order $p^a$ if, in the cyclic primary decomposition of $G_p$, the maximum factor order $p^a$ has multiplicity one. Thus $G_p\cong\Zz_{p^a}$ when $a=1$, and $G_p\cong\Zz_{p^a}\times H$ with $p^{a-1}H=0$ when $a\ge 2$. Note that $p^a\in\{2,3,4\}$ all occur among uniformly mixing Cayley graphs, namely $K_2$ on $\Zz_2$, $K_3$ on $\Zz_3$, and $C_4$ or $K_4$ on $\Zz_4$. Our last theorem shows that $p^a=4$ is a sharp threshold.

\begin{thm}\label{thm:unique}
Let $X=\Cay(G,S)$ be a simple Cayley graph on a finite abelian group $G$ of order $n$ and exponent $E$. Then the following three statements hold.
\begin{enumerate}[\upshape (1)]
  \item Suppose that for some prime $p$, the Sylow $p$-subgroup of $G$ has a unique largest cyclic factor of order $p^a\ge 4$, so either $a\ge 2$ for an arbitrary prime $p$, or $a=1$ for a prime $p\ge 5$. If $p^a>4$, then $X$ does not admit uniform mixing. If $p^a=4$, then every uniform mixing time $t$ satisfies
  \[
    e^{2it|T|}=-1,~~\mbox{where}~~ T=\{s\in S:\mbox{the }\Zz_4\mbox{-coordinate of }s\mbox{ is odd}\}.
  \]
  \item If $X$ admits uniform mixing, then $E^2\le 12n$.
  \item Let $d\ge 0$ be an integer. Every uniform mixing time on $\Zz_4\times\Zz_2^d$ satisfies $e^{2it|T|}=-1$ and hence $t/\pi\in\Qq$. Moreover, no simple Cayley graph on $\Zz_{2^a}\times\Zz_2^d$ with $a\ge 3$, on $\Zz_{p^a}\times\Zz_p^d$ with $p$ odd and $a\ge 2$, or on $\Zz_p\times\Zz_2^d$ with $p\ge 5$ prime admits uniform mixing.
\end{enumerate}
\end{thm}

The rest of this paper is organized as follows. Section~\ref{sec:prelim} collects basic definitions and preliminary lemmas used in the proofs. In Section~\ref{sec:uncond}, we prove Theorems~\ref{thm:basic}, \ref{thm:bip}, \ref{thm:srg}, and~\ref{thm:spread}. Section~\ref{sec:primary} gives the proof of Theorem~\ref{thm:unique}, and Section~\ref{sec:square} is devoted to the proof of Theorem~\ref{thm:square}. Section~\ref{sec:conclusion} concludes this paper.

\section{Preliminaries}\label{sec:prelim}

Throughout this paper, let $I_n$ and $J_n$ denote the $n\times n$ identity matrix and all-ones matrix, respectively. For a prime $p$, we write $\Ff_p$ for the finite field with $p$ elements. For an integer $m\ge 2$, let $\Zz_m$ be the ring of integers modulo $m$ and let $\Zz_m^\times$ be its group of units. Let $\overline{\Qq}$ denote the algebraic closure of $\Qq$ in $\Cc$, and let $S^1=\{z\in\Cc:|z|=1\}$ be the unit circle. For a nonzero root of unity $z$, we write $\ord(z)$ for its multiplicative order.

\subsection{Spectral projectors and Fourier transform on abelian groups}\label{subsec:fourier}

Let $A\in\Zz^{n\times n}$ be a real symmetric matrix with distinct eigenvalues $\lambda_1,\dots,\lambda_m$ and real orthogonal spectral projectors $E_{\lambda_1},\dots,E_{\lambda_m}$. Then
\[
  A=\sum_{j=1}^m \lambda_j E_{\lambda_j} ~~\mbox{and}~~ U(t)=\exp(itA)=\sum_{j=1}^m e^{it\lambda_j}E_{\lambda_j}.
\]
Let $\mu_A(z)\in\Qq[z]$ be the minimal polynomial of $A$. Since $A$ is real symmetric, $\mu_A(z)$ has simple real roots. By Lagrange interpolation, we have $E_\lambda=f_\lambda(A)$, where
\[
  f_\lambda(z)=\frac{\mu_A(z)}{(z-\lambda)\mu'_A(\lambda)}\in\Qq(\lambda)[z].
\]
As $A$ has integer entries, every entry of $E_\lambda$ belongs to $\Qq(\lambda)$. In particular, if $A$ is integral, then $E_\lambda\in\Qq^{n\times n}$ for every eigenvalue $\lambda$.

The following lemma verifies the integrality hypothesis on $nE_\lambda$ in Theorem~\ref{thm:basic} for normal integral Cayley graphs.

\begin{lem}\label{lem:normal-proj}
Let $X=\Cay(G,S)$ be a normal integral Cayley graph on a finite group $G$ of order $n$. Then $nE_\lambda\in\Zz^{n\times n}$ for every eigenvalue $\lambda$ of $X$.
\end{lem}

\begin{proof}
Since $S$ is a union of conjugacy classes of $G$, the element $\sum_{s\in S}s$ lies in the center of the group algebra $\Cc[G]$. By Schur's lemma, in the right regular representation it acts as the scalar
\[
  \lambda_\pi=\frac{1}{d_\pi}\sum_{s\in S}\chi_\pi(s)
\]
on the isotypic component of each irreducible representation $\pi$ of $G$, where $\chi_\pi$ and $d_\pi$ denote the character and degree of $\pi$. By character orthogonality, the orthogonal projector $P_\pi$ onto the $\pi$-isotypic component has entries $(P_\pi)_{gh}=\frac{d_\pi}{n}\chi_\pi(g^{-1}h)$. Summing $nP_\pi$ over all irreducible representations $\pi$ with $\lambda_\pi=\lambda$, we see that every entry of $nE_\lambda$ is an algebraic integer. Since $X$ is integral, we also have $nE_\lambda\in\Qq^{n\times n}$. As every rational algebraic integer is an integer, we obtain $nE_\lambda\in\Zz^{n\times n}$.
\end{proof}

Now let $G$ be a finite abelian group of order $n$ written additively, and let $\widehat{G}$ be its character group. Let $w:G\to\Zz$ be a symmetric weight function with $w(-g)=w(g)$ and $w(0)=0$. Define the matrix $A_w$ by $(A_w)_{uv}=w(v-u)$. Then the characters $\chi\in\widehat{G}$ form an orthogonal eigenbasis of $A_w$. The eigenvalue corresponding to $\chi$ and the $0$-th column of $U(t)=\exp(itA_w)$ are given by
\begin{equation}\label{eq:abelian-walk}
  \lambda_\chi=\sum_{g\in G}w(g)\chi(g)=\lambda_{-\chi}
  ~~\mbox{and}~~
  U(t)_{g,0}=\frac{1}{n}\sum_{\chi\in\widehat{G}}e^{it\lambda_\chi}\chi(g).
\end{equation}
Since $U(t)_{g+h,h}=U(t)_{g,0}$ for all $g,h\in G$, the matrix $A_w$ admits uniform mixing at time $t$ if and only if $|U(t)_{g,0}|=1/\sqrt{n}$ for every $g\in G$.

\subsection{An inequality for polynomials with reciprocal roots}\label{subsec:sinh}

The following lemma gives an inequality for polynomials with nonnegative coefficients that vanish at a reciprocal pair off the unit circle.

\begin{lem}\label{lem:sinh}
Let $D\ge 1$ be an integer and let $F(Z)=-1+\sum_{j=1}^D c_j Z^j$ be a polynomial with real coefficients $c_j\ge 0$. If $F(\beta)=F(\beta^{-1})=0$ for some $\beta\in\Cc^\times$ with $|\beta|\neq 1$, then
\[
  \sum_{j=1}^{D-1}(D-j)c_j > D.
\]
\end{lem}

\begin{proof}
Replacing $\beta$ by $\beta^{-1}$ if necessary, we may assume that $0<|\beta|<1$. Write $\beta=e^{-a+i\theta}$ with $a>0$ and $\theta\in\Rr$. Subtracting $e^{-2Da}\overline{F(\beta^{-1})}=0$ from $F(\beta)=0$ cancels the term with $j=D$. Dividing the resulting identity by $2e^{-Da}$, we obtain
\[
  \sinh(Da)=\sum_{j=1}^{D-1}c_j e^{ij\theta}\sinh((D-j)a),
\]
where $\sinh(x)=\frac{e^{x}-e^{-x}}{2}$.
Since $\sinh(Da)>0$, there exists at least one index $j$ with $1\le j\le D-1$ and $c_j>0$. Note that $\sinh$ is strictly convex on $(0,\infty)$ and $\sinh(0)=0$. Hence we have
\[
  \sinh((D-j)a)<\frac{D-j}{D}\sinh(Da)
\]
for all $1\le j\le D-1$. Applying the triangle inequality and dividing by $\sinh(Da)$ gives the desired inequality.
\end{proof}

\subsection{Spectral coordinates and common Laurent factors}\label{subsec:common-factor}

Let $G$ be a finite abelian group of order $n$ and exponent $E$, and let $S\subseteq G\setminus\{0\}$ be an inverse-closed generating set of size $k=|S|$. Put $\Gamma=\Zz_E^\times$. Each $u\in\Gamma$ defines a Galois automorphism $\sigma_u\in\Gal(\Qq(\zeta_E)/\Qq)$ by $\sigma_u(\zeta_E)=\zeta_E^u$, where $\zeta_E=e^{2\pi i/E}$. It is clear that $\sigma_u(\lambda_\chi)=\lambda_{u\chi}$ for every $\chi\in\widehat{G}$. By Fourier inversion on $G$, the equality $\lambda_{u\chi}=\lambda_\chi$ holds for all $\chi\in\widehat{G}$ and $u\in\Gamma$ if and only if $uS=S$ for all $u\in\Gamma$. This condition holds if and only if $\Cay(G,S)$ is integral.

Define the rational eigenvalue space $V$, its dimension $r$, and the $\Gamma$-average $\bar{v}$ by
\[
  V=\Span_\Qq\{\lambda_\chi:\chi\in\widehat{G}\},\qquad r=\dim_\Qq V,\qquad \bar{v}=\frac{1}{|\Gamma|}\sum_{u\in\Gamma}\sigma_u(v)~~(v\in V).
\]
Since $\sigma_u(V)=V$ for every $u\in\Gamma$ and $\lambda_0=k\in\Qq$, the map $v\mapsto\bar{v}$ is a $\Qq$-linear projection from $V$ onto $\Qq$. Because $\Cay(G,S)$ is connected, we have $\lambda_\chi<k$ for all $\chi\neq 0$. As $\sigma_u(\lambda_\chi)=\lambda_{u\chi}<k$ for each $u\in\Gamma$, we obtain
\begin{equation}\label{eq:avg-max}
  \bar{\lambda}_0=k>\bar{\lambda}_\chi ~~\mbox{for all }\chi\in\widehat{G}\setminus\{0\}.
\end{equation}

Let $\Lambda\subseteq V$ be a free abelian group of rank $r$ containing $\{\lambda_\chi-k:\chi\in\widehat{G}\}$. Fix a $\Zz$-basis $\omega_1,\dots,\omega_r$ of $\Lambda$. For $v=\sum_{j=1}^r m_j\omega_j\in\Lambda$, write $Z^v=Z_1^{m_1}\cdots Z_r^{m_r}\in\Qq[Z_1^{\pm 1},\dots,Z_r^{\pm 1}]$. Put $D_\chi=Z^{\lambda_\chi-k}$, so that $D_0=1$. For $\eta\in\widehat{G}$ and $g\in G$, define the Laurent polynomials
\[
  C_\eta(Z)=\sum_{\chi\in\widehat{G}}\frac{D_{\chi+\eta}}{D_\chi},\qquad
  B_g(Z)=\sum_{\chi\in\widehat{G}}D_\chi\chi(g),\qquad
  B'_g(Z)=\sum_{\chi\in\widehat{G}}D_\chi^{-1}\chi(-g).
\]
Note that $C_0(Z)=n$. By character orthogonality on $G$, we have
\begin{equation}\label{eq:fourier-prod}
  B_g(Z)B'_g(Z)=\sum_{\eta\in\widehat{G}}C_\eta(Z)\eta(g) ~~\mbox{for all }g\in G.
\end{equation}
By Fourier inversion, it follows from \eqref{eq:fourier-prod} that
\begin{equation}\label{eq:fourier}
  C_\eta(Z)=0\mbox{ for all }\eta\neq 0
  ~~\Longleftrightarrow~~
  B_g(Z)B'_g(Z)=n\mbox{ for all }g\in G.
\end{equation}
Notice that multiplying all $D_\chi$ by a common Laurent monomial unit leaves both $C_\eta(Z)$ and $B_g(Z)B'_g(Z)$ unchanged. At the point $z=(e^{it\omega_1},\dots,e^{it\omega_r})\in(S^1)^r$, we have $B'_g(z)=\overline{B_g(z)}$ and $B_g(z)=ne^{-itk}U(t)_{g,0}$. Therefore, $\Cay(G,S)$ admits uniform mixing at time $t$ if and only if $C_\eta(z)=0$ for every $\eta\in\widehat{G}\setminus\{0\}$.

By Schanuel's theorem for complex exponentials \cite[Theorem~1.1]{OpenAI} (see also \cite{Lang,Sutherland}), if $\alpha_1,\dots,\alpha_r\in\Cc$ are linearly independent over $\Qq$, then
\begin{equation}\label{eq:schanuel}
  \trdeg_\Qq\Qq(\alpha_1,\dots,\alpha_r,e^{\alpha_1},\dots,e^{\alpha_r})\ge r.
\end{equation}
Following Balani \cite[Section~4]{Balani} and Cao and Luo \cite[Section~3]{CL}, we use \eqref{eq:schanuel} to obtain a common Laurent factor whenever $r\ge 2$.

\begin{lem}\label{lem:factor}
Suppose that $r\ge 2$ and $\Cay(G,S)$ admits uniform mixing at time $t$. Then for every free abelian group $\Lambda\subseteq V$ of rank $r$ containing $\{\lambda_\chi-k:\chi\in\widehat{G}\}$, the Laurent polynomials $C_\eta(Z)$ with $\eta\in\widehat{G}\setminus\{0\}$ share a common nonunit factor in $\Qq[Z_1^{\pm 1},\dots,Z_r^{\pm 1}]$.
\end{lem}

\begin{proof}
Let $z_j=e^{it\omega_j}$ for $1\le j\le r$. Since $t\neq 0$ and $\omega_1,\dots,\omega_r$ are linearly independent over $\Qq$, the numbers $it\omega_1,\dots,it\omega_r$ are also linearly independent over $\Qq$. By \eqref{eq:schanuel}, we have
\[
  \trdeg_\Qq\Qq(it\omega_1,\dots,it\omega_r,z_1,\dots,z_r)\ge r.
\]
Note that $\omega_j\in\Qq(\zeta_E)\subseteq\overline{\Qq}$ for each $j$, so $it\omega_j$ is algebraic over $\Qq(it)$. Since $\trdeg_\Qq\Qq(it)\le 1$, we obtain $\trdeg_\Qq\Qq(z_1,\dots,z_r)\ge r-1$.

Let $\mathfrak{p}$ be the kernel of the evaluation homomorphism $\Qq[Z_1^{\pm 1},\dots,Z_r^{\pm 1}]\to\Cc$ defined by $Z_j\mapsto z_j$. Since $\Qq[Z_1^{\pm 1},\dots,Z_r^{\pm 1}]/\mathfrak{p}$ has transcendence degree at least $r-1$ over $\Qq$, the prime ideal $\mathfrak{p}$ has height at most $1$. For every $\eta\neq 0$, we have $C_\eta(z)=0$ by \eqref{eq:fourier} and $C_\eta(1,\dots,1)=n\neq 0$. Thus $C_\eta$ is a nonzero element of $\mathfrak{p}$, which implies that $\mathfrak{p}$ has height $1$. Because $\Qq[Z_1^{\pm 1},\dots,Z_r^{\pm 1}]$ is a unique factorization domain, every height-$1$ prime ideal is principal. Any generator of $\mathfrak{p}$ is a common nonunit factor of all $C_\eta(Z)$ with $\eta\neq 0$.
\end{proof}

When the first basis coordinate records the rational projection $\bar{\lambda}_\chi-k$, we can normalize this common factor into a monic polynomial in one variable.

\begin{prop}\label{prop:endpoint-gcd}
Let $\Lambda\subseteq V$ be a rank-$r$ lattice containing $\{\lambda_\chi-k:\chi\in\widehat{G}\}$. Suppose that $\Lambda$ has a $\Zz$-basis in which the first coordinate of $\lambda_\chi-k$ equals $-c_0(k-\bar{\lambda}_\chi)$ for all $\chi\in\widehat{G}$, where $c_0\in\Qq^\times$ is fixed. Write $X=Z_1$ and $Y=(Z_2,\dots,Z_r)$. For each $\eta\neq 0$, let $\widetilde{C}_\eta(X,Y)\in\Zz[Y^{\pm 1}][X]$ be obtained from $C_\eta(X,Y)$ by multiplying by the smallest power of $X$ that clears negative $X$-exponents, so that $\widetilde{C}_\eta(0,Y)\neq 0$. If $\{C_\eta(X,Y):\eta\neq 0\}$ share a common nonunit factor in $\Qq[X^{\pm 1},Y^{\pm 1}]$, then the monic greatest common divisor $F(X,Y)$ of $\{\widetilde{C}_\eta(X,Y):\eta\neq 0\}$ in $\Qq(Y)[X]$ satisfies the following properties:
\begin{enumerate}[\upshape (1)]
  \item $\deg_X F(X,Y)\ge 1$ and $F(X,Y)\in\Zz[Y^{\pm 1}][X]$;
  \item $F(X,Y)$ divides $\widetilde{C}_\eta(X,Y)$ in $\Zz[Y^{\pm 1}][X]$ for every $\eta\neq 0$;
  \item $F(0,Y)=\pm Y^m$ for some $m\in\Zz^{r-1}$.
\end{enumerate}
In particular, for every $y\in(\Cc^\times)^{r-1}$, there exists $x\in\Cc^\times$ such that $F(x,y)=0$ and $C_\eta(x,y)=0$ for all $\eta\neq 0$.
\end{prop}

\begin{proof}
Choose $\eta_0\in\widehat{G}\setminus\{0\}$ such that $\bar{\lambda}_{\eta_0}$ is minimal. For any $\chi\in\widehat{G}$, the $X$-exponent of $D_{\chi+\eta_0}/D_\chi$ is $c_0(\bar{\lambda}_{\chi+\eta_0}-\bar{\lambda}_\chi)$. By \eqref{eq:avg-max}, the equality $\bar{\lambda}_{\chi+\eta_0}-\bar{\lambda}_\chi=-(k-\bar{\lambda}_{\eta_0})$ holds uniquely at $\chi=0$. Since $\bar{\lambda}_{-\chi}=\bar{\lambda}_\chi$, the equality $\bar{\lambda}_{\chi+\eta_0}-\bar{\lambda}_\chi=k-\bar{\lambda}_{\eta_0}$ holds uniquely at $\chi=-\eta_0$. Thus both the highest and lowest powers of $X$ in $C_{\eta_0}(X,Y)$ come from a single character, and their coefficients in $\Zz[Y^{\pm 1}]$ are monomial units.

Consequently, the cleared polynomial $\widetilde{C}_{\eta_0}(X,Y)\in\Zz[Y^{\pm 1}][X]$ has both leading coefficient and constant term in $\Zz[Y^{\pm 1}]^\times$. No nonunit factor of $\widetilde{C}_{\eta_0}(X,Y)$ in $\Qq[Y^{\pm 1}][X]$ can belong to $\Qq[Y^{\pm 1}]$. Therefore, any common nonunit factor of $\{C_\eta:\eta\neq 0\}$ has positive degree in $X$, which implies that $\deg_X F(X,Y)\ge 1$. Dividing $\widetilde{C}_{\eta_0}(X,Y)$ by its leading coefficient gives a monic polynomial in $\Zz[Y^{\pm 1}][X]$ divisible by $F(X,Y)$ in $\Qq(Y)[X]$. Since $\Zz[Y^{\pm 1}]$ is a unique factorization domain, Gauss's lemma gives $F(X,Y)\in\Zz[Y^{\pm 1}][X]$ and shows that $F(X,Y)$ divides every $\widetilde{C}_\eta(X,Y)$ in $\Zz[Y^{\pm 1}][X]$. As $F(0,Y)$ divides the unit $\widetilde{C}_{\eta_0}(0,Y)$ in $\Zz[Y^{\pm 1}]$, we obtain $F(0,Y)=\pm Y^m$. Finally, for any $y\in(\Cc^\times)^{r-1}$, the polynomial $F(X,y)$ is monic of positive degree with $F(0,y)\neq 0$, so it has a root $x\in\Cc^\times$. This completes the proof.
\end{proof}

\subsection{An uncertainty bound on prime cyclic groups}\label{subsec:haagerup}

In Section~\ref{sec:square}, we use Haagerup's Fourier minor argument \cite{Haagerup} on $\Zz_p$. Let $p$ be a prime and let $\omega=e^{2\pi i/p}$. For a function $h:\Zz_p\to\Cc$, its discrete Fourier transform is defined by $\widehat{h}(j)=\sum_{a=0}^{p-1}h(a)\omega^{aj}$ for $j\in\Zz_p$.

\begin{lem}\label{lem:haagerup}
Let $p$ be a prime. Every nonzero function $h:\Zz_p\to\Cc$ satisfies
\[
  |\supp h|+|\supp\widehat{h}|\ge p+1.
\]
Moreover, there exists a constant $M_p<\infty$ depending only on $p$ such that every function $f:\Zz_p\to\Cc^\times$ with $\widehat{f}(j)\widehat{(1/f)}(-j)=p$ for all $j\in\Zz_p$ satisfies
\[
  \frac{\max_{a\in\Zz_p}|f(a)|}{\min_{a\in\Zz_p}|f(a)|}\le M_p.
\]
\end{lem}

\begin{proof}
To prove the first inequality, we show that every square submatrix of $(\omega^{aj})_{0\le a,j<p}$ is invertible. Let $a_1,\dots,a_m\in\Zz_p$ be distinct row indices and let $0\le j_1<\dots<j_m<p$ be column indices. In $\Zz[x_1,\dots,x_m]$, the Vandermonde polynomial $\Delta(x)=\prod_{1\le u<v\le m}(x_v-x_u)$ divides $\det(x_u^{j_v})_{1\le u,v\le m}$. Write $\det(x_u^{j_v})=Q(x_1,\dots,x_m)\Delta(x)$ with $Q\in\Zz[x_1,\dots,x_m]$. Put $y_u=x_u-1$ and expand $x_u^{j_v}=\sum_{c\ge 0}\binom{j_v}{c}y_u^c$. The lowest homogeneous part of $\det(x_u^{j_v})$ in $y_1,\dots,y_m$ has degree $\binom{m}{2}$ and equals $\det\bigl(\binom{j_v}{u-1}\bigr)_{1\le u,v\le m}\Delta(y)$. Since $\binom{j}{u-1}$ is a polynomial in $j$ of degree $u-1$ with leading coefficient $1/(u-1)!$, elementary row operations give
\[
  Q(1,\dots,1)=\det\left[\binom{j_v}{u-1}\right]_{1\le u,v\le m}=\frac{\prod_{1\le u<v\le m}(j_v-j_u)}{\prod_{u=1}^m (u-1)!}.
\]
Because $0\le j_1<\dots<j_m<p$, we have $Q(1,\dots,1)\not\equiv 0\pmod p$. In $\Zz[\omega]$, we have $\omega^{a_u}\equiv 1\pmod{1-\omega}$, which implies that $Q(\omega^{a_1},\dots,\omega^{a_m})\equiv Q(1,\dots,1)\not\equiv 0\pmod{1-\omega}$. Since $1-\omega$ is a prime element dividing $p$ in $\Zz[\omega]$ and $\Delta(\omega^{a_1},\dots,\omega^{a_m})\neq 0$, we obtain $\det(\omega^{a_u j_v})\neq 0$. If $|\supp h|+|\supp\widehat{h}|\le p$, then $\widehat{h}$ has at least $|\supp h|$ zeros, which contradicts the invertibility of the corresponding $|\supp h|\times |\supp h|$ submatrix.

For the second statement, assume by contradiction that there exists a sequence $f^{(s)}:\Zz_p\to\Cc^\times$ such that $\widehat{f^{(s)}}(j)\widehat{(1/f^{(s)})}(-j)=p$ for all $j\in\Zz_p$, while
\[
  R_s=\frac{\max_a |f^{(s)}(a)|}{\min_a |f^{(s)}(a)|}\longrightarrow\infty ~~\mbox{as }s\to\infty.
\]
Put $M_s=\max_a |f^{(s)}(a)|$ and $N_s=\max_a |1/f^{(s)}(a)|$, so that $M_s N_s=R_s\to\infty$. By compactness, after passing to a subsequence, the normalized vectors $u^{(s)}=f^{(s)}/M_s$ and $v^{(s)}=(1/f^{(s)})/N_s$ converge to nonzero vectors $u$ and $v$ on $\Zz_p$. For each $a\in\Zz_p$, we have $|u^{(s)}(a)v^{(s)}(a)|=R_s^{-1}\to 0$. Thus $\supp u\cap\supp v=\emptyset$, so $|\supp u|+|\supp v|\le p$. Similarly, for each $j\in\Zz_p$, we have $\widehat{u^{(s)}}(j)\widehat{v^{(s)}}(-j)=pR_s^{-1}\to 0$, which gives $|\supp\widehat{u}|+|\supp\widehat{v}|\le p$. Adding these two bounds yields
\[
  |\supp u|+|\supp\widehat{u}|+|\supp v|+|\supp\widehat{v}|\le 2p,
\]
contradicting the first inequality applied to $u$ and $v$. This completes the proof.
\end{proof}

\section{Proofs of Theorems \ref{thm:basic}, \ref{thm:bip}, \ref{thm:srg}, and \ref{thm:spread}}\label{sec:uncond}

\subsection{Proofs of Theorems \ref{thm:basic} and \ref{thm:bip}}\label{subsec:basic-bip}

\begin{proof}[Proof of Theorem~\ref{thm:basic}]
Let $E_\lambda$ ($\lambda\in\Spec(A)$) be the real orthogonal spectral projectors of $A$. By Subsection~\ref{subsec:fourier}, every entry $(E_\lambda)_{vv}$ lies in $\Qq(\lambda)\subseteq\overline{\Qq}$. Fix a vertex $v\in V(X)$. Since $|U(t)_{vv}|^2=1/n$, we have
\[
  \sum_{\lambda,\mu\in\Spec(A)}(E_\lambda)_{vv}(E_\mu)_{vv}e^{it(\lambda-\mu)}-\frac{1}{n}=0.
\]
Group the terms on the left-hand side according to distinct differences $\delta=\lambda-\mu\in\overline{\Qq}$. At $t=0$, each exponential $e^{it\delta}$ equals $1$, and the sum evaluates to
\[
  \left(\sum_{\lambda\in\Spec(A)}(E_\lambda)_{vv}\right)^2-\frac{1}{n}=1-\frac{1}{n}\neq 0
\]
since $n\ge 2$. Thus at least one coefficient in this $\overline{\Qq}$-linear combination of exponentials is nonzero. Assume by contradiction that $t\in\overline{\Qq}$. Because $t\neq 0$, the numbers $it\delta$ for distinct differences $\delta$ are distinct algebraic numbers. By the Lindemann--Weierstrass theorem \cite{Baker}, their exponentials $e^{it\delta}$ are linearly independent over $\overline{\Qq}$, a contradiction. Hence $t$ is transcendental.

Suppose now that $X$ is $k$-regular and integral, and that $nE_\lambda\in\Zz^{n\times n}$ for every $\lambda\in\Spec(A)$. Put $x=e^{it}$ and define the matrix Laurent polynomial $V(z)=\sum_{\lambda\in\Spec(A)}E_\lambda z^\lambda$. By \eqref{eq:flat-def}, we have
\begin{equation}\label{eq:Vz-unit}
  V(x)_{uv}V(x^{-1})_{uv}=\frac{1}{n} ~~\mbox{for all }u,v\in V(X).
\end{equation}
Since $V(1)_{vv}=1\neq 1/\sqrt{n}$, the Laurent polynomial $V(z)_{vv}V(z^{-1})_{vv}-1/n$ is not identically zero, so $x\in\overline{\Qq}$. Assume by contradiction that $x$ is not an algebraic unit. Then there exists a non-archimedean absolute value $|\cdot|_\nu$ on $\Qq(x)$ such that $|x|_\nu\neq 1$. Since $-t$ is also a uniform mixing time, we may replace $x$ by $x^{-1}$ if necessary and assume that $|x|_\nu>1$. Because $X$ is connected and $k$-regular, $k$ is a simple eigenvalue with $nE_k=J_n$, so $|(nE_k)_{uv}|_\nu=1$ for all $u,v\in V(X)$. For every eigenvalue $\lambda<k$, the matrix $nE_\lambda$ has integer entries, which gives $|(nE_\lambda)_{uv}x^\lambda|_\nu\le |x|_\nu^\lambda<|x|_\nu^k$. By the ultrametric inequality, we obtain $|nV(x)_{uv}|_\nu=|x|_\nu^k$, and hence $|V(x)_{uv}|_\nu=|n|_\nu^{-1}|x|_\nu^k$. Together with \eqref{eq:Vz-unit}, this implies that
\[
  |V(x^{-1})_{uv}|_\nu=\frac{|n|_\nu^{-1}}{|n|_\nu^{-1}|x|_\nu^k}=|x|_\nu^{-k} ~~\mbox{for all }u,v\in V(X).
\]
Since $n\ge 2$ and $\Tr(A)=0$, there exists an eigenvalue $\lambda<k$ of $A$. Choose a nonzero eigenvector $w\in\Qq(x)^n$ of $V(x^{-1})$ with eigenvalue $x^{-\lambda}$, and pick $u\in V(X)$ maximizing $|w_u|_\nu>0$. From $(V(x^{-1})w)_u=x^{-\lambda}w_u$ and the ultrametric inequality, we deduce that
\[
  |x|_\nu^{-\lambda}|w_u|_\nu=\left|\sum_{v\in V(X)}V(x^{-1})_{uv}w_v\right|_\nu\le |x|_\nu^{-k}|w_u|_\nu,
\]
contradicting $|x|_\nu^{-\lambda}>|x|_\nu^{-k}$. Therefore, $x=e^{it}$ is an algebraic unit.

If $t/\pi$ were algebraic and irrational, then $x=(-1)^{t/\pi}$ (with $\log(-1)=i\pi$) would be transcendental by the Gelfond--Schneider theorem \cite{Gelfond,Schneider}, contradicting $x\in\overline{\Qq}$. Thus $t/\pi$ is either rational or transcendental. Finally, Lemma~\ref{lem:normal-proj} shows that the conclusion applies to every normal integral Cayley graph.
\end{proof}

\begin{proof}[Proof of Theorem~\ref{thm:bip}]
Let $X$ be a $k$-regular bipartite graph with bipartition $V(X)=V_1\sqcup V_2$ that admits uniform mixing at time $t$. Since $X$ is connected, we have $k\ge 1$. Counting edges between $V_1$ and $V_2$ gives $k|V_1|=k|V_2|$, so $|V_1|=|V_2|=n/2$. With respect to $V_1\sqcup V_2$, even powers of $A$ vanish on the off-diagonal blocks and odd powers of $A$ vanish on the diagonal blocks. In $U(t)=\cos(tA)+i\sin(tA)$, entries with $u,v$ in the same part are real, whereas entries with $u,v$ in opposite parts are purely imaginary. By \eqref{eq:flat-def}, every entry of $M=\sqrt{n}\,U(t)$ lies in $\{\pm 1,\pm i\}\subseteq\Zz[i]$.

Since $M$ has algebraic entries, every eigenvalue $\sqrt{n}\,e^{it\lambda}$ of $M$ is algebraic, so $e^{it\lambda}\in\overline{\Qq}$ for all $\lambda\in\Spec(A)$. Assume by contradiction that some $\lambda\in\Spec(A)$ is irrational, so that $\lambda/k\in\overline{\Qq}\setminus\Qq$. If $e^{itk}\neq 1$, then $e^{it\lambda}=(e^{itk})^{\lambda/k}$ (with nonzero logarithm $itk$) is transcendental by the Gelfond--Schneider theorem. If $e^{itk}=1$, then $itk=2m\pi i$ for some nonzero integer $m$, and $e^{it\lambda}=(-1)^{2m\lambda/k}$ is again transcendental by the Gelfond--Schneider theorem. Both cases contradict $e^{it\lambda}\in\overline{\Qq}$. Hence every eigenvalue of $A$ is rational and therefore an integer.

Put $x=e^{it}$. For any $v\in V(X)$, we have $U(t)_{vu}^2=1/n$ if $u$ lies in the same part as $v$, and $U(t)_{vu}^2=-1/n$ otherwise. Because $U(t)$ is symmetric and $|V_1|=|V_2|=n/2$, we obtain
\[
  U(2t)_{vv}=(U(t)^2)_{vv}=\sum_{u\in V(X)}U(t)_{vu}^2=\frac{|V_1|-|V_2|}{n}=0
\]
for every $v\in V(X)$, and thus $\Tr(U(2t))=0$. Order the eigenvalues of $A$ with multiplicity as $k=\lambda_1>\lambda_2\ge\dots\ge\lambda_{n-1}>\lambda_n=-k$. Multiplying $\sum_{j=1}^n x^{2\lambda_j}=0$ by $x^{2k}$ gives
\[
  x^{4k}+\sum_{j=2}^{n-1}x^{2(k+\lambda_j)}+1=0,
\]
where $2\le 2(k+\lambda_j)\le 4k-2$ for all $2\le j\le n-1$ (the middle sum is empty when $n=2$). It follows that $x$ is an algebraic unit.

Next, consider the monic polynomial
\[
  Q(Y)=\det(YI_n-M)\det(YI_n-\overline{M})\in\Zz[i][Y].
\]
Since $Q(Y)$ is fixed coefficientwise under complex conjugation, we have $Q(Y)\in\Zz[Y]$. Because $n^{-1/2}M$ is unitary, all $2n$ complex roots of $Q(Y)$ have modulus $\sqrt{n}$. In particular, every Galois conjugate of $\mu_+=\sqrt{n}\,x^k$ and $\mu_-=\sqrt{n}\,x^{-k}$ over $\Qq$ is a root of $Q(Y)$ and has modulus $\sqrt{n}$. For any $\sigma\in\Gal(\overline{\Qq}/\Qq)$, we obtain $|\sigma(x^{2k})|=|\sigma(\mu_+)|/|\sigma(\mu_-)|=1$. Thus $x^{2k}$ is an algebraic unit whose Galois conjugates all lie on $S^1$. By Kronecker's theorem \cite{Kronecker}, $x^{2k}$ is a root of unity, so $t/\pi\in\Qq$.
\end{proof}

\subsection{Auxiliary lemmas and proof of Theorem \ref{thm:srg}}\label{subsec:srg}

Let $X$ be a connected noncomplete strongly regular graph with parameters $(n,k,\lambda,c)$, where adjacent vertices have $\lambda$ common neighbors and nonadjacent vertices have $c$ common neighbors. Then $1\le k\le n-2$ and $c\ge 1$. From $A^2=(k-c)I_n+(\lambda-c)A+cJ_n$, the matrix $A$ has two distinct eigenvalues $r>s$ on the subspace orthogonal to the all-ones vector, satisfying $r+s=\lambda-c$ and $rs=c-k\le 0$. Since $X$ contains an induced path on three vertices (with eigenvalues $\pm\sqrt{2}$ and $0$), eigenvalue interlacing gives $s\le -\sqrt{2}$ and $r\ge 0$. In particular, if $s\in\Zz$, then $s\le -2$. Moreover, applying $(A-rI_n)(A-sI_n)=cJ_n$ to the all-ones vector gives $(k-r)(k-s)=nc$.

Put $x=e^{it}$, $d=r-s>0$, $m=k-r>0$, $d_0=m+d=k-s$, $z_1=e^{itd}$, $z_0=e^{itd_0}$, and $\zeta=z_1-1$. The spectral projectors onto the $k$-, $r$-, and $s$-eigenspaces are $\frac{1}{n}J_n$, $\frac{1}{d}(A-sI_n-\frac{d_0}{n}J_n)$, and $I_n-\frac{1}{n}J_n-\frac{1}{d}(A-sI_n-\frac{d_0}{n}J_n)$, respectively. Hence the nonedge, edge, and diagonal entries of $nde^{-its}U(t)$ are given by
\begin{equation}\label{eq:srg-entries}
  W_2=d(z_0-1)-d_0\zeta,\qquad W_1=W_2+n\zeta,\qquad W_0=W_2+n(d-s\zeta).
\end{equation}
Since $X$ is connected and noncomplete, all three entry types appear in $U(t)$, so $X$ admits uniform mixing at time $t$ if and only if $|W_i|^2=nd^2$ for $i=0,1,2$.

\begin{lem}\label{lem:srg-quad}
Let $X$ be a connected noncomplete strongly regular graph admitting uniform mixing at time $t$, and keep the notation above. Set $L=|\zeta|^2=2-z_1-z_1^{-1}$. Then $L\in(0,4]$, the eigenvalues $r$ and $s$ are integers with $r\ge 0$ and $s\le -2$, and $L$ satisfies $P(L)=0$, where
\begin{equation}\label{eq:srg-P}
  P(L)=4nrs(r+1)(s+1)L^2 + 4d^2(2nrs+nr+ns+n+d^2)L + 4(n-4)d^4.
\end{equation}
Furthermore, if $r\ge 1$, then $x\in\overline{\Qq}$ and every Galois conjugate of $x$ over $\Qq$ has modulus $1$.
\end{lem}

\begin{proof}
We first verify that $z_1\neq 1$, so $L\in(0,4]$. If $z_1=1$, then $\zeta=0$ and $|W_2|^2=nd^2$ gives $|z_0-1|=\sqrt{n}\le 2$, which forces $n=4$. The only connected noncomplete regular graph on $4$ vertices is $C_4$, which has $(k,r,s)=(2,0,-2)$, $d=2$, $d_0=4$, and $z_0=z_1^2=1$, contradicting $|z_0-1|=2$.

Write $T=\operatorname{Im}\zeta$ and $W_2=X_0+iY_0$ with $X_0,Y_0\in\Rr$. Then $2\operatorname{Re}\zeta=-L$ and $4T^2=L(4-L)$. Define $D_i=(|W_i|^2-|W_2|^2)/n$ for $i=0,1$. Expanding $|W_1|^2$ and $|W_0|^2$ by \eqref{eq:srg-entries}, we have
\begin{equation}\label{eq:srg-D}
  0=D_1=-LX_0+2TY_0+nL ~~\mbox{and}~~ 0=D_0+sD_1=2dX_0+n\bigl(d^2+Ls(r+1)\bigr).
\end{equation}
It follows from \eqref{eq:srg-D} that $X_0=-n\bigl(d^2+Ls(r+1)\bigr)/(2d)$ and $2TY_0=L(X_0-n)$. Squaring the second relation and substituting $4T^2=L(4-L)$ and $Y_0^2=nd^2-X_0^2$, we obtain $L(4-L)(nd^2-X_0^2)=L^2(X_0-n)^2$. Multiplying by $4d^2/(nL)$ gives
\[
  \frac{4d^2}{n}\Bigl(L(X_0-n)^2-(4-L)(nd^2-X_0^2)\Bigr)=0,
\]
which expands directly to $P(L)=0$ in \eqref{eq:srg-P}.

We next exclude irrational eigenvalues. Assume by contradiction that $r$ and $s$ are irrational. Then $r$ and $s$ are quadratic conjugates over $\Qq$ with equal multiplicity $(n-1)/2$. From $\Tr(A)=k+\frac{n-1}{2}(r+s)=0$, we obtain $r+s=-2k/(n-1)\in\Zz$. Since $1\le k\le n-2$, we have $-2<-2k/(n-1)<0$, which forces $r+s=-1$ and $k=(n-1)/2$. Then $(k-r)(k-s)=nc$ yields $c=(n-1)/4$, $rs=(1-n)/4$, $d=\sqrt{n}>2$, and $r,s=(-1\pm\sqrt{n})/2$. Substituting these values into \eqref{eq:srg-P} gives
\[
  P(L)=\frac{n}{4}\Bigl((n-1)^2 L^2-8n(n-3)L+16n(n-4)\Bigr),
\]
whose roots are $4\bigl(1-(d\pm 1)^{-2}\bigr)\in(0,4)\cap\overline{\Qq}$. Thus $L\in\overline{\Qq}$. Since $z_1^2-(2-L)z_1+1=0$, we obtain $z_1\in\overline{\Qq}$, which implies that $\zeta,X_0,Y_0,W_2$, and $z_0=1+(W_2+d_0\zeta)/d$ all belong to $\overline{\Qq}$. On the other hand, $z_1=e^{itd}\neq 1$ has nonzero logarithm $itd$, and $d_0/d=(1+\sqrt{n})/2\in\overline{\Qq}\setminus\Qq$ because $\sqrt{n}\notin\Qq$. By the Gelfond--Schneider theorem, $z_0=z_1^{d_0/d}$ is transcendental, a contradiction. Therefore, $r$ and $s$ are integers with $r\ge 0$ and $s\le -2$.

Finally, suppose that $r\ge 1$. Then $rs(r+1)(s+1)>0$, and $n>4$ because every connected noncomplete graph on at most $4$ vertices is $C_4$ with $r=0$. Hence both the leading coefficient of $P(L)$ and $P(0)=4(n-4)d^4$ are positive. Moreover, evaluating \eqref{eq:srg-P} at $L=4$ gives
\[
  P(4)=\frac{16d^2}{n}\bigl(X_0(4)-n\bigr)^2=4n(r+s)^2(r+s+2)^2\ge 0.
\]
If $L=4$, then $z_1=-1$ and $x^{2d}=1$. If $0<L<4$, then $P$ is a quadratic polynomial over $\Zz$ with one root in $(0,4)$, positive product of roots, and $P(4)\ge 0$. Thus the second root of $P$ also lies in $(0,4]$, so every Galois conjugate of $L$ lies in $(0,4]$. From $z_1+z_1^{-1}=2-L$ and $z_1=x^d$, we conclude that $x\in\overline{\Qq}$ and every Galois conjugate of $x$ has modulus $1$.
\end{proof}

\begin{lem}\label{lem:srg-unit}
Under the assumptions of Lemma~\ref{lem:srg-quad} with $r\ge 1$, put $a=r\ge 1$, $b=-s-1\ge 1$, $u=ab$, and $v=(a+1)(b+1)=u+d$. Then $h=|a-b|\in\{0,1\}$, $x=e^{it}$ is an algebraic unit, and $x$ is a root of unity.
\end{lem}

\begin{proof}
Note that $m=k-r=c-rs-r=c+u$ and $nc=m(m+d)=(c+u)(c+v)$. By \eqref{eq:srg-entries} and $|W_i|=\sqrt{n}\,d$, the triangle inequality gives $|W_0-W_2|=n|r-sz_1|\le 2\sqrt{n}\,d$ and $|W_0-W_1|=n|(r+1)-(s+1)z_1|\le 2\sqrt{n}\,d$. Since $|z_1|=1$, we have $|r+s|\le 2d/\sqrt{n}$ and $|r+s+2|\le 2d/\sqrt{n}$. Because $r+s=a-b-1$ and $r+s+2=a-b+1$, we obtain $\max\{|r+s|,|r+s+2|\}=h+1$, and hence
\begin{equation}\label{eq:srg-hbound}
  (h+1)\sqrt{n}\le 2d ~~\mbox{and}~~ n=c+u+v+\frac{uv}{c}\ge (\sqrt{u}+\sqrt{v})^2.
\end{equation}
Assume by contradiction that $h\ge 2$, and let $l=\min\{a,b\}\ge 1$. Then $u=l(l+h)>(l+\frac{1}{2})^2$ and $v-u=2l+h+1\ge 2\sqrt{u}+1$. This gives $\sqrt{v}\ge\sqrt{u}+1$, so $\sqrt{n}\ge 2\sqrt{u}+1>2l+2$. Using $h\ge 2$, we obtain
\[
  (h+1)\sqrt{n}>(h+1)(2l+2)=2hl+2h+2l+2>4l+2h+2=2d,
\]
contradicting \eqref{eq:srg-hbound}. Therefore, we have $h\in\{0,1\}$.

For $i>0$, write $S_i=x^i+x^{-i}$. Taking real parts in $W_2=d(z_0-1)-(m+d)\zeta$ gives $2X_0=d(S_{m+d}-2)+(m+d)L$. Similarly, expanding $|W_1|^2-|W_2|^2=0$ with $W_1=W_2+n\zeta$ and $2\operatorname{Re}((z_0-1)\bar{\zeta})=S_m-S_{m+d}+L$ yields $-nL=d(S_m-S_{m+d})+\bigl(d-2(m+d)\bigr)L$. Substituting $X_0=-n(d^2+Ls(r+1))/(2d)$ and $nc=m(m+d)$ into these two equations, we obtain
\begin{equation}\label{eq:srg-S}
  S_{m+d}=2-n+FL ~~\mbox{and}~~ S_m=2-n+HL,
  ~~\mbox{where}~~
  F=\frac{u(m+d)^2}{cd^2},~~ H=\frac{vm^2}{cd^2},
\end{equation}
and $F-H=(n-2m-d)/d$.

Assume by contradiction that $x$ is not an algebraic unit. Then there is a finite valuation $\nu$ on $\Qq(x)$, normalized by $\nu(p)=1$ at a rational prime $p$, such that $w=|\nu(x)|>0$. Then $\nu(S_i)=-iw<0$ for every $i>0$, and $\nu(L)=-dw<0$. Since $2-n\in\Zz$ satisfies $\nu(2-n)\ge 0$, it follows from \eqref{eq:srg-S} that
\[
  \nu(F)=\nu(S_{m+d})-\nu(L)=-mw<0 ~~\mbox{and}~~ \nu(H)=\nu(S_m)-\nu(L)=(d-m)w.
\]
Since $F,H\in\Qq$, both $mw$ and $dw$ are positive integers. Because $\nu(F)<\nu(H)$, we have $\nu(F-H)=\nu(F)=-mw$. On the other hand, $F-H=(n-2m-d)/d$ gives $\nu(F-H)\ge -\nu(d)$. Thus $1\le mw\le\nu(d)$, so $p\mid d$.

Observe next that $\nu(u)=\nu(v)\le\nu(d)$ is impossible. Indeed, if $\nu(u)=\nu(v)\le\nu(d)$, then
\[
  0<dw=\nu(H)-\nu(F)=2\bigl(\nu(m)-\nu(m+d)\bigr),
\]
so $\nu(m)>\nu(m+d)$. This implies $\nu(m+d)=\nu(d)<\nu(m)$, and hence $\nu(c)=\nu(m-u)=\nu(u)$. Substituting $\nu(m+d)=\nu(d)$ and $\nu(c)=\nu(u)$ into $F=u(m+d)^2/(cd^2)$ gives $\nu(F)=0$, contradicting $\nu(F)=-mw<0$.

If $h=0$, then $a=b$, $d=2a+1$, $u=a^2$, and $v=(a+1)^2$. In this case $\gcd(d,uv)=1$, so $\nu(u)=\nu(v)=0<\nu(d)$, which is impossible. If $h=1$, put $j=\max\{a,b\}\ge 2$, so that $d=2j$, $u=j(j-1)$, and $v=j(j+1)$. Any prime $p\mid j$ satisfies $\nu(u)=\nu(v)=\nu(j)\le\nu(d)$, which is again impossible. The remaining case is $p=2$ with $j$ odd, so $j\ge 3$ and $\nu(d)=1$. Then $mw\le\nu(d)=1$ and $dw\ge 1$ imply $m\le d$. However, for $j\ge 3$ we have $m=c+j(j-1)\ge 1+j(j-1)>2j=d$, a contradiction. Therefore, $x$ is an algebraic unit. Combining this with Lemma~\ref{lem:srg-quad} and Kronecker's theorem \cite{Kronecker}, we conclude that $x$ is a root of unity.
\end{proof}

\begin{proof}[Proof of Theorem~\ref{thm:srg}]
Put $x=e^{it}$. If $X=K_n$ with $n\ge 2$, then $A=J_n-I_n$ and $U(t)=x^{-1}\bigl(I_n+\frac{x^n-1}{n}J_n\bigr)$. Off-diagonal entries have modulus $|x^n-1|/n$. Setting $|x^n-1|=\sqrt{n}$ gives $x^n+x^{-n}=2-n$, which automatically makes the diagonal modulus $|1+(x^n-1)/n|$ equal to $1/\sqrt{n}$. Since $|x^n-1|\le 2$, uniform mixing holds if and only if $n\in\{2,3,4\}$ and $|x^n-1|=\sqrt{n}$. This yields $x^2=\pm i$ (so $x^4=-1$) for $K_2$, $x^3$ a primitive cube root of unity for $K_3$, and $x^4=-1$ for $K_4$.

Assume now that $X$ is connected and noncomplete. By Lemma~\ref{lem:srg-quad}, $X$ is integral with $r\ge 0$ and $s\le -2$. If $r=0$, then $c-k=-rs=0$, so $c=k$. In this case any two nonadjacent vertices have the same open neighborhood, so nonadjacency partitions $V(X)$ into $q\ge 2$ independent sets of equal size $b=-s\ge 2$, with $n=qb$ and $A=J_n-I_q\otimes J_b$. Since $J_n$ and $I_q\otimes J_b$ commute, we obtain
\[
  U(t)=I_n+\frac{x^{-b}-1}{b}(I_q\otimes J_b)+x^{-b}\frac{x^n-1}{n}J_n.
\]
The off-part entries equal $x^{-b}(x^n-1)/n$, so $|x^n-1|=\sqrt{n}\le 2$. As $n=qb\ge 4$, this forces $q=b=2$, $n=4$, $X\cong C_4$, and $x^4=-1$. Conversely, when $X\cong C_4$ and $x^4=-1$, we have $x^2=\pm i$, so the entries of $U(t)$ are $\pm 1/2$ and $\pm i/2$, giving uniform mixing.

It remains to consider $r\ge 1$. By Lemma~\ref{lem:srg-unit}, $x$ is a root of unity (so $t/\pi\in\Qq$), $L=2-x^d-x^{-d}$ is an algebraic integer, and $h=|a-b|\in\{0,1\}$. We divide the remaining analysis into two cases.

\medskip\noindent\textit{Case (1): $h=0$.}
Here $a=b\ge 1$ and $d=2a+1\ge 3$. By \eqref{eq:srg-hbound}, we have $n\ge(\sqrt{u}+\sqrt{v})^2=d^2\ge 9$, and \eqref{eq:srg-P} can be rewritten as
\[
  4P(L)=n\bigl((4-L)d^2+L\bigr)^2-16d^4(4-L).
\]
Since $P(4)=4n>0$, every Galois conjugate $L'$ of $L$ lies in $(0,4)$ and satisfies $n\le 16/(4-L')$. Hence $4-L'\le 16/n\le 16/9$, which gives $L'\in(2,4)$ and $|3-L'|<1$. Because $3-L$ is an algebraic integer whose conjugates all have modulus less than $1$, we obtain $L=3$. Then $P(3)=0$ gives $n=16d^4/(d^2+3)^2<16$. Since $n\ge d^2$ and $d\ge 3$ is odd, we deduce that $d=3$ and $n=9$. Thus $a=b=1$, $(r,s)=(1,-2)$, and $9=c+5+4/c$ gives $c=2$, $k=4$, and $\lambda=1$. From $L=3$, we see that $z_1=x^3$ is a primitive cube root of unity and $z_0=x^6=z_1^2$. Conversely, when $1+z_1+z_1^2=0$, equation \eqref{eq:srg-entries} gives $(W_2,W_1,W_0)=(-9z_1,-9,-9z_1^2)$, so uniform mixing holds. To verify that $(9,4,1,2)$ determines $K_3\mathbin{\square}K_3$ uniquely, note that $\lambda=1$ partitions the $18$ edges of $X$ into $6$ edge-disjoint triangles, with each vertex in $2$ triangles. Their intersection graph on $6$ vertices is $3$-regular and triangle-free, hence isomorphic to $K_{3,3}$, so $X$ is the line graph of $K_{3,3}$, namely $K_3\mathbin{\square}K_3$.

\medskip\noindent\textit{Case (2): $h=1$.}
Here $d=2j$, $u=j(j-1)$, and $v=j(j+1)$ for an integer $j\ge 2$. By \eqref{eq:srg-hbound}, we have $2\sqrt{n}\le 4j$, so $n\le 4j^2$, and
\[
  4j^2-2 < 2j^2+2j\sqrt{j^2-1}=(\sqrt{u}+\sqrt{v})^2 \le n \le 4j^2.
\]
Therefore, we have $n\in\{4j^2-1,4j^2\}$.

Suppose first that $n=4j^2-1$. Then the two roots of $P(L)$ in \eqref{eq:srg-P} are $4$ and $4-4/(4j^4-5j^2+1)\in(3,4)\cap\Qq$. Since $L$ is an algebraic integer, we must have $L=4$ and $z_1=-1$. By \eqref{eq:srg-D}, we obtain $X_0=n$, so $Y_0^2=nd^2-n^2=n$. Comparing $W_2=d(z_0-1)+2(m+d)$ with $X_0+iY_0=n+iY_0$ gives $d\operatorname{Im}z_0=Y_0=\pm\sqrt{n}$. Thus $(\operatorname{Re}z_0)^2=1-n/d^2=1/d^2$, and $z_0+z_0^{-1}=2\operatorname{Re}z_0=\pm 2/d\notin\Zz$ because $d=2j\ge 4$. This contradicts the fact that $z_0+z_0^{-1}$ is an algebraic integer.

Consequently, we have $n=4j^2$. In this case $P(L)$ is a nonzero scalar multiple of $(L-4)^2$, so $L=4$, $z_1=x^{2j}=-1$, $X_0=n$, and $Y_0=0$. Solving $4j^2=c+2j^2+j^2(j^2-1)/c$ gives $c=j(j\pm 1)$, so $m=c+j(j-1)=2j(j-e)$ with $e\in\{0,1\}$ and $r=j-e$. From $W_2=d(z_0-1)+2(m+d)=4j^2$, we obtain $z_0=2e-1=(-1)^e$. Since $z_1=x^{2j}=-1$ and $m+d=2j(j-e+1)$, we also have $z_0=z_1^{j-e+1}=(-1)^{j-e+1}$. Hence $(-1)^{j-e+1}=(-1)^e$, which holds if and only if $j$ is even. Conversely, for any even $j\ge 2$ and $x^{2j}=-1$, equation \eqref{eq:srg-entries} gives $(W_2,W_1,W_0)=(n,-n,\pm n)$, so uniform mixing holds. This completes the proof of Theorem~\ref{thm:srg}.
\end{proof}

\subsection{Proof of Theorem \ref{thm:spread}}\label{subsec:spreads}

\begin{proof}[Proof of Theorem~\ref{thm:spread}]
Let $H_1,\dots,H_{q+1}$ be a spread in an abelian group $G$ of order $q^2$. For $i\neq j$, we have $H_i\cap H_j=\{0\}$ and $|H_i|=|H_j|=q$, so $H_i+H_j=G$. Taking annihilators in $\widehat{G}$ gives $|H_i^\perp|=q$ and $H_i^\perp\cap H_j^\perp=(H_i+H_j)^\perp=\{0\}$. Hence $H_1^\perp,\dots,H_{q+1}^\perp$ form a spread in $\widehat{G}$. Let $w_1,\dots,w_{q+1}\in\Zz$ be the weights assigned to $H_1\setminus\{0\},\dots,H_{q+1}\setminus\{0\}$, and put $T=\sum_{i=1}^{q+1}w_i$ and $d_i=T-w_i$. For any $\chi\in H_i^\perp\setminus\{0\}$, character orthogonality gives $\sum_{g\in H_i\setminus\{0\}}\chi(g)=q-1$ and $\sum_{g\in H_j\setminus\{0\}}\chi(g)=-1$ for $j\neq i$. Thus
\begin{equation}\label{eq:spread-eigs}
  \lambda_0=(q-1)T ~~\mbox{and}~~ \lambda_\chi=qw_i-T=\lambda_0-qd_i ~~\mbox{for all }\chi\in H_i^\perp\setminus\{0\}.
\end{equation}
Put $z=e^{-iqt}$, $\xi_i=z^{d_i}$, and $C=1-\sum_{i=1}^{q+1}\xi_i$. Evaluating \eqref{eq:abelian-walk} over the dual spread $H_1^\perp,\dots,H_{q+1}^\perp$, we obtain
\begin{equation}\label{eq:spread-walk}
  q^2 e^{-it\lambda_0}U(t)_{g,0}=
  \begin{cases}
    1+(q-1)\sum_{i=1}^{q+1}\xi_i = q-(q-1)C, & \mbox{if }g=0,\\[3pt]
    C+q\xi_i, & \mbox{if }g\in H_i\setminus\{0\}.
  \end{cases}
\end{equation}
It follows from \eqref{eq:spread-walk} that uniform mixing holds at time $t$ if and only if $|q-(q-1)C|=q$ and $|C+q\xi_i|=q$ for all $1\le i\le q+1$. In particular, $C=0$ is always a sufficient condition.

We first prove part~(1). Assume that $w_i\ge 0$ for all $1\le i\le q+1$. Connectedness requires at least two positive weights, so $0\le w_i<T$ and $1\le d_i\le T$ for each $i$. If $C=0$, then $\sum_{i=1}^{q+1}z^{d_i}=\sum_{i=1}^{q+1}z^{-d_i}=1$. Let $D=\max_i d_i\le T$. Multiplying $\sum_{i=1}^{q+1}z^{-d_i}=1$ by $z^D$ shows that $z$ is an algebraic unit, and every Galois conjugate $\beta$ of $z$ satisfies $\sum_{i=1}^{q+1}\beta^{d_i}=\sum_{i=1}^{q+1}\beta^{-d_i}=1$. Note that
\[
  \sum_{i=1}^{q+1}(D-d_i)=(q+1)D-\sum_{i=1}^{q+1}(T-w_i)=(q+1)D-qT\le D
\]
since $D\le T$. By Lemma~\ref{lem:sinh}, every Galois conjugate of $z$ lies on $S^1$. By Kronecker's theorem \cite{Kronecker}, $z=e^{-iqt}$ is a root of unity, so $t/\pi\in\Qq$.

Suppose next that $C\neq 0$. The two circles $|\xi|=1$ and $|C+q\xi|=q$ intersect in at most two points. If $\xi_1,\dots,\xi_{q+1}$ all equal a single value $\xi$, then $|C+q\xi|=|1-\xi|=q\ge 2$, which forces $q=2$ and $\xi=z^{d_1}=-1$. Otherwise, $\xi_1,\dots,\xi_{q+1}$ take two distinct values $\xi,\eta\in S^1$ with positive multiplicities $l$ and $m$, where $l+m=q+1$. Since $\xi$ and $\eta$ lie on both $|\zeta|=1$ and $|\zeta+C/q|=1$, the midpoint $(\xi+\eta)/2$ equals $-C/(2q)$, so $C=-q(\xi+\eta)$. Substituting $C=1-l\xi-m\eta$ and $q=l+m-1$ gives
\[
  (l-1)\xi+(m-1)\eta=-1.
\]
If $l=1$, then $(m-1)\eta=-1$ with $m\ge 2$, so $m=2$ and $\eta=-1$; the case $m=1$ is symmetric. If $l\ge 2$ and $m\ge 2$, then the triangle inequality gives $|l-m|\le 1$. Equality $|l-m|=1$ would force $\eta=-\xi$ and $C=-q(\xi+\eta)=0$, contrary to $C\neq 0$. Hence $l=m$, which gives $\xi+\eta=-1/(l-1)\in\Rr\setminus\{0\}$. For $\xi,\eta\in S^1$, this implies $\eta=\bar{\xi}=\xi^{-1}$, so $z^{d_i+d_j}=\xi\eta=1$. In all cases, a positive power of $z$ equals $\pm 1$, and thus $t/\pi\in\Qq$.

We now prove part~(2). On $\Ff_p^2$, scalar multiplication by $\Ff_p^\times$ fixes every line through $0$, so the matrix $A_w$ is $\Ff_p^\times$-invariant.
\begin{enumerate}[\upshape (i)]
  \item For $p=5$ and $(w_1,\dots,w_6)=(4,4,2,-1,-1,-2)$, we have $T=6$, $\lambda_0=24$, and $(d_1,\dots,d_6)=(2,2,4,7,7,8)$. By \eqref{eq:spread-eigs}, the spectrum is $(24^1,14^8,4^4,(-11)^8,(-16)^4)$ with simple strict maximum $24$, and
  \[
    \sum_{i=1}^6 z^{d_i}-1 = 2z^2+z^4+2z^7+z^8-1 = (z^2+z-1)P_1(z).
  \]
  \item For $p=3$ and $(w_1,\dots,w_4)=(7,5,-1,-2)$, we have $T=9$, $\lambda_0=18$, and $(d_1,\dots,d_4)=(2,4,10,11)$. By \eqref{eq:spread-eigs}, the spectrum is $(18^1,12^2,6^2,(-12)^2,(-15)^2)$ with simple strict maximum $18$, and
  \[
    \sum_{i=1}^4 z^{d_i}-1 = z^2+z^4+z^{10}+z^{11}-1 = (z^3+z^2-1)P_3(z).
  \]
\end{enumerate}
Since $P_1$ and $P_3$ are reciprocal, $P_1(e^{5it})=0$ implies $P_1(e^{-5it})=0$ and hence $C=0$ in \eqref{eq:spread-walk}; similarly, $P_3(e^{3it})=0$ gives $C=0$ for $p=3$. Thus uniform mixing holds at every unit-circle root.

Put $u=z+z^{-1}$. The trace polynomials of $P_1$ and $P_3$ are
\[
  T_1(u)=z^{-3}P_1(z)=u^3+u^2-3u-1 ~~\mbox{and}~~ T_3(u)=z^{-4}P_3(z)=u^4-4u^2+u+1.
\]
Evaluating $T_1(u)$ at $u=-3,-2,-1,0,1,2$ gives $-10,1,2,-1,-2,5$, so $T_1$ has one real root in $(-3,-2)$ and two real roots in $(-2,2)$. Evaluating $T_3(u)$ at $u=-3,-2,-1,0,1,2$ gives $41,-1,-3,1,-1,3$, so $T_3$ has one real root in $(-3,-2)$ and three real roots in $(-2,2)$. Since $T_1(\pm 1)\neq 0$ and $T_3(\pm 1)\neq 0$, neither polynomial has a rational root. Moreover, if $T_3(u)=(u^2+au+b)(u^2-au+c)$ in $\Zz[u]$, then $bc=1$ forces $b=c=\pm 1$, which gives linear term $a(c-b)u=0$, a contradiction. Therefore, $T_1$ and $T_3$ are irreducible over $\Qq$.

Choose a real root $u_0\in(-2,2)$ of $T_1$ (or $T_3$). Since $u_0^2-4<0$, the quadratic $z^2-u_0 z+1=0$ is irreducible over $\Qq(u_0)\subseteq\Rr$ and yields a root $z_0\in S^1$ with $[\Qq(z_0):\Qq]=2[\Qq(u_0):\Qq]$. Hence $P_1$ and $P_3$ are irreducible over $\Qq$. Because the conjugate root of $T_1$ (or $T_3$) in $(-3,-2)$ lifts to real roots of $P_1$ (or $P_3$) off $S^1$, the root $z_0$ has a Galois conjugate outside $S^1$ and is not a root of unity. Finally, $e^{it}$ satisfies the monic equation $P_1(Z^5)=0$ (or $P_3(Z^3)=0$) with constant term $1$, so $e^{it}$ is an algebraic unit of infinite multiplicative order. This completes the proof.
\end{proof}

\section{Proof of Theorem \ref{thm:unique}}\label{sec:primary}

We prove Theorem~\ref{thm:unique} using three auxiliary lemmas that treat the invariant spectrum for $a\ge 2$, the moving spectrum for $a\ge 2$, and cyclic Sylow $p$-subgroups of prime order $p\ge 5$.

\subsection{Auxiliary lemmas}\label{subsec:primary-aux}

Assume first that $a\ge 2$ in Theorem~\ref{thm:unique}(1). Then $G$ decomposes as
\begin{equation}\label{eq:G-decomp}
  G=\Zz_{p^a}\times H\times K,~~\mbox{where}~~ p^{a-1}H=0 ~~\mbox{and}~~ p\nmid |K|,
\end{equation}
for a finite abelian $p$-group $H$ (possibly trivial) and a finite abelian group $K$. Write elements of $G$ as $(b,h,y)$ and identify $\widehat{\Zz_{p^a}}$ with $\Zz_{p^a}$ via $b\mapsto e^{2\pi i jb/p^a}$ for $j\in\Zz_{p^a}$. Define the character $\eta\in\widehat{G}$ of order $p$ and the subset $T\subseteq S$ by
\[
  \eta(b,h,y)=e^{2\pi i b/p} ~~\mbox{and}~~ T=\{(b,h,y)\in S : p\nmid b\}.
\]
Since $S$ generates $G$, the set $T$ is nonempty. Let $\tau\in\Gamma=\Zz_E^\times$ be the multiplier that acts as $1+p^{a-1}$ on $\Zz_{p^a}\times H$ and as $1$ on $K$. Because $p^{a-1}H=0$, we have $\tau(b,h,y)=((1+p^{a-1})b,h,y)$, so $\tau$ has order $p$. For every character $\chi=(j,\psi,\gamma)\in\widehat{\Zz_{p^a}}\times\widehat{H}\times\widehat{K}$, we have $\tau\chi=(j+jp^{a-1},\psi,\gamma)=\chi+j\eta$. Thus $\tau$ fixes $\chi$ if $p\mid j$, and the $\langle\tau\rangle$-orbit of $\chi$ is the coset $\chi+\langle\eta\rangle$ if $p\nmid j$.

\begin{lem}\label{lem:primary-fixed}
Let $G$ be as in \eqref{eq:G-decomp} with $a\ge 2$, and let $X=\Cay(G,S)$ be a connected simple Cayley graph such that $\sigma_\tau$ acts trivially on $V$. If $X$ admits uniform mixing at time $t$, then $p=2$, $a=2$, and $e^{2it|T|}=-1$.
\end{lem}

\begin{proof}
Since $\sigma_\tau$ fixes $V$, we have $\lambda_{\chi+\eta}=\lambda_\chi$ for all $n(p-1)/p$ characters $\chi=(j,\psi,\gamma)$ with $p\nmid j$. Evaluating $C_\eta=0$ at time $t$ gives
\[
  0=\sum_{\chi\in\widehat{G}}e^{it(\lambda_{\chi+\eta}-\lambda_\chi)}=\frac{n(p-1)}{p}+\sum_{p\mid j}e^{it(\lambda_{\chi+\eta}-\lambda_\chi)}.
\]
If $p$ is odd, then $n(p-1)/p>n/2$, whereas the remaining sum has $n/p<n/2$ terms of modulus $1$, a contradiction. Thus $p=2$, and cancellation requires $e^{it(\lambda_{\chi+\eta}-\lambda_\chi)}=-1$ for every character $\chi$ with $2\mid j$.

Assume by contradiction that $a\ge 3$. Consider the character $\chi(b,h,y)=i^b$, whose first coordinate $j=2^{a-2}$ is even. Since $\eta(b,h,y)=(-1)^b$, we have
\[
  \lambda_\chi-\lambda_{\chi+\eta}=2\sum_{(b,h,y)\in T}i^b.
\]
Because $S=-S$ and $b$ is odd for every $(b,h,y)\in T$, pairing each $s\in T$ with $-s$ gives $i^b+i^{-b}=0$. Thus $\lambda_\chi-\lambda_{\chi+\eta}=0$, which yields $1=e^{0}=-1$, a contradiction. Therefore, we have $a=2$. Taking $\chi=0$, where $\lambda_0-\lambda_\eta=2|T|$, we obtain $e^{2it|T|}=-1$.
\end{proof}

\begin{lem}\label{lem:primary-moving}
Let $G$ be as in \eqref{eq:G-decomp} with $a\ge 2$, and let $X=\Cay(G,S)$ be a connected simple Cayley graph. If $\sigma_\tau$ acts nontrivially on $V$, then $X$ does not admit uniform mixing.
\end{lem}

\begin{proof}
Assume by contradiction that $X$ admits uniform mixing at time $t$. Put $\sigma=\sigma_\tau$. Since $\sigma$ acts nontrivially on $V$, we have $r=\dim_\Qq V\ge 2$. For each $\chi\in\widehat{G}$, define
\[
  b_\chi=\frac{1}{p}\sum_{c=0}^{p-1}\sigma^c(\lambda_\chi) ~~\mbox{and}~~ \beta_\chi=\lambda_\chi-b_\chi.
\]
Then $V=V^\sigma\oplus W$, where $V^\sigma=\{v\in V:\sigma(v)=v\}$ and $W=\ker\bigl(\frac{1}{p}\sum_{c=0}^{p-1}\sigma^c\bigr)$. Notice that $\beta_\chi=0$ and $b_\chi=\lambda_\chi$ when $p\mid j$, whereas $b_{\chi+l\eta}=b_\chi$ for all $1\le l<p$ when $p\nmid j$. Choose a $\Qq$-basis of $V$ formed by $1\in\Qq$, a basis of $V^\sigma\cap\ker(v\mapsto\bar{v})$, and a basis of $W$. Dividing these basis vectors by a suitable positive integer $D$, we obtain a lattice $\Lambda\subseteq V$ of rank $r$ containing all $\lambda_\chi$ and $\lambda_\chi-k$, such that the first coordinate of $\lambda_\chi-k$ is $-D(k-\bar{\lambda}_\chi)$. Denote the variables corresponding to $V^\sigma$ by $Z=(X,Z')$ and those corresponding to $W$ by $Y$. By Lemma~\ref{lem:factor}, the Laurent polynomials $\{C_\nu(Z,Y):\nu\neq 0\}$ share a common nonunit factor. For each $1\le l<p$, we have
\begin{equation}\label{eq:split}
  C_{l\eta}(Z,Y)=\sum_{p\mid j}Z^{b_{\chi+l\eta}-b_\chi}+\sum_{p\nmid j}Y^{\beta_{\chi+l\eta}-\beta_\chi}.
\end{equation}
We treat $p=2$ and odd $p$ separately.

\medskip\noindent\textit{Case (1): $p=2$.}
Here $l=1$, and for odd $j$ we have $\sigma(\beta_\chi)=\beta_{\chi+\eta}=-\beta_\chi$. Since $\sigma$ acts nontrivially on $V$, there exists an odd-$j$ character $\chi$ with $\beta_\chi\neq 0$. Thus the second sum in \eqref{eq:split} contains a nonconstant monomial $Y^{-2\beta_\chi}$ with a positive integer coefficient. Following \cite[Lemma~3.7 and Proposition~3.8]{CL}, let $H(Z,Y)$ be an irreducible common nonunit factor of $\{C_\nu:\nu\neq 0\}$ in $\Qq[Z^{\pm 1},Y^{\pm 1}]$. If $H$ depended only on $Z$, then $H$ would divide the positive integer coefficient of $Y^{-2\beta_\chi}$ in $C_\eta(Z,Y)$, which is impossible. Hence $H(Z,Y)$ has positive exponent width (largest minus smallest exponent) in some variable $Y_1$ of $Y$. Setting $Z=(1,\dots,1)$ leaves the second sum in \eqref{eq:split} unchanged and turns the first sum into $n/2$. Since all coefficients in $C_\eta(1,Y)$ are positive, $C_\eta(1,Y)$ has the same $Y_1$-width as $C_\eta(Z,Y)$. Because exponent widths are additive on products and do not increase under specialization, $H(1,Y)$ also has positive $Y_1$-width and is nonconstant. Substituting $Y_s=t^{N_s}$ with integers $N_s$ separating the monomials of $H(1,Y)$ yields a Laurent polynomial in $t$ with at least two terms. Choosing a root $t_0\in\Cc^\times$ gives a point $y\in(\Cc^\times)^{\dim W}$ such that $H(1,y)=0$, so $C_\nu(1,y)=0$ for all $\nu\neq 0$.

At $(Z,Y)=(1,y)$, the specialized phases $D_\chi=y^{\beta_\chi}$ satisfy $D_\chi=1$ for $2\mid j$ and $D_{\tau\chi}=y^{-\beta_\chi}=D_\chi^{-1}$ for $2\nmid j$. Consider $g_0=0$ and $g_1=(2^{a-1},0,0)\in G$. For every $\chi=(j,\psi,\gamma)$, we have $\chi(g_1)=(-1)^j\in\{\pm 1\}$ and $\tau g_1=g_1$. Hence, for $c\in\{0,1\}$, we obtain
\[
  B'_{g_c}(1,y)=\sum_{\chi\in\widehat{G}}D_\chi^{-1}\chi(-g_c)=\sum_{\chi\in\widehat{G}}D_{\tau\chi}\chi(\tau g_c)=B_{g_c}(1,y).
\]
By \eqref{eq:fourier}, we have $B_{g_c}(1,y)^2=n$, so $B_{g_0}(1,y),B_{g_1}(1,y)\in\{\pm\sqrt{n}\}$. On the other hand,
\[
  B_{g_0}(1,y)+B_{g_1}(1,y)=\sum_{\chi\in\widehat{G}}D_\chi\bigl(1+(-1)^j\bigr)=2\sum_{2\mid j}1=n.
\]
Thus $n\le 2\sqrt{n}$, which forces $n\le 4$. Since $2^a\mid n$ and $a\ge 2$, we get $n=4$ and $G=\Zz_4$. However, on $\Zz_4$ we have $\tau=-1$ and $-S=S$, which contradicts the nontriviality of $\sigma$ on $V$.

\medskip\noindent\textit{Case (2): $p$ is odd.}
Choose a real linear functional $v:W\otimes_\Qq\Rr\to\Rr$ that separates the finitely many distinct vectors $\beta_\chi$. Write $v_\chi=v(\beta_\chi)$ and set
\[
  M=\max_{\chi\in\widehat{G}}|v_\chi|>0 ~~\mbox{and}~~ H_*=\max_{\chi\in\widehat{G},\,1\le l<p}(v_{\chi+l\eta}-v_\chi).
\]
Pick $\chi_0$ with $|v_{\chi_0}|=M$. Since $\beta_{\chi_0}\neq 0$, we have $p\nmid j_0$, and the $\langle\tau\rangle$-orbit $\{\beta_{\chi_0+l\eta}:0\le l<p\}$ consists of $p$ distinct vectors summing to $0$. Consequently, the $p$ real numbers $v_{\chi_0+l\eta}$ ($0\le l<p$) are pairwise distinct and have sum $0$. Because $p-1\ge 2$, if $v_{\chi_0}=M$, then the remaining $p-1$ distinct numbers have mean $-M/(p-1)$ and minimum strictly less than $-M/(p-1)$; if $v_{\chi_0}=-M$, then they have mean $M/(p-1)$ and maximum strictly greater than $M/(p-1)$. In both cases, we obtain
\begin{equation}\label{eq:range}
  H_* > \frac{p}{p-1}M.
\end{equation}

We next prove that the $\Gamma$-averaged eigenvalues satisfy
\begin{equation}\label{eq:gaps}
  |\bar{\lambda}_{\chi+l\eta}-\bar{\lambda}_\chi|\le\frac{p}{p-1}|T|~~(1\le l<p)
  ~~\mbox{and}~~
  k-\bar{\lambda}_\chi\ge |T|~~(p\nmid j).
\end{equation}
By the Chinese remainder theorem, we have $\Gamma\cong\Zz_{p^a}^\times\times\Gamma_K$, where $\Gamma_K=\Zz_{\exp(K)}^\times$. For $s=(b,h,y)\in S$ and $\chi=(\chi_p,\gamma)\in\widehat{G_p}\times\widehat{K}$, the $\Gamma$-average of $\chi(s)$ equals the $\Zz_{p^a}^\times$-average $A_p(\chi_p;b,h)$ of $\chi_p(b,h)$ multiplied by the $\Gamma_K$-average $A_K(\gamma;y)\in[-1,1]$ of $\gamma(y)$. If $s\in S\setminus T$, then $p\mid b$ and $\eta(s)=1$, so $s$ contributes $0$ to $\bar{\lambda}_{\chi+l\eta}-\bar{\lambda}_\chi$. If $s\in T$, then $\chi_p(b,h)$ is a root of unity of order $p^m$ ($0\le m\le a$), whose $\Zz_{p^a}^\times$-average is $1$ if $m=0$, $-1/(p-1)$ if $m=1$, and $0$ if $m\ge 2$. Since any two elements of $\{1,-1/(p-1),0\}$ differ by at most $p/(p-1)$ and $|A_K(\gamma;y)|\le 1$, summing over $s\in T$ gives the first bound in \eqref{eq:gaps}. Furthermore, when $p\nmid j$ and $s=(b,h,y)\in T$, the first factor $e^{2\pi i jb/p^a}$ has order $p^a$ while $\psi(h)$ has order dividing $p^{a-1}$. Hence $\chi_p(b,h)$ has order $p^a\ge p^2$, so $A_p(\chi_p;b,h)=0$. Only the $k-|T|$ elements of $S\setminus T$ can contribute to $\bar{\lambda}_\chi$, giving $\bar{\lambda}_\chi\le k-|T|$ and proving \eqref{eq:gaps}.

Now let $R>1$. Specialize $Z'=(1,\dots,1)$ and $Y_s=R^{v(w_s)}$ on the basis $\{w_s\}$ of $W$, so that $Y^{\beta_\chi}=R^{v_\chi}$ for all $\chi\in\widehat{G}$. By Proposition~\ref{prop:endpoint-gcd}, there exists $x_R\in\Cc^\times$ at which $C_\nu=0$ for all $\nu\neq 0$. Put $b_R=D\log|x_R|\in\Rr$. Then $D_\chi=x_R^{-D(k-\bar{\lambda}_\chi)}R^{v_\chi}$ satisfies $\log|D_\chi|=-(k-\bar{\lambda}_\chi)b_R+v_\chi\log R$. Choose $l\in\{1,\dots,p-1\}$ attaining $H_*$. In \eqref{eq:split}, the second sum is real and greater than $R^{H_*}$, while by \eqref{eq:gaps} the first sum has $n/p$ terms of modulus at most $\exp\bigl(\frac{p|T|}{p-1}|b_R|\bigr)$. From $C_{l\eta}=0$, we obtain $R^{H_*}\le n\exp\bigl(\frac{p|T|}{p-1}|b_R|\bigr)$, which implies that
\[
  |T||b_R|-M\log R \ge \left(\frac{p-1}{p}H_*-M\right)\log R - \frac{p-1}{p}\log n \longrightarrow +\infty ~~\mbox{as }R\to\infty,
\]
thanks to \eqref{eq:range}. Choose a sequence $R_m\to\infty$. Whenever $b_{R_m}<0$, replace every $D_\chi$ by $D_\chi^{-1}$; this preserves $D_0=1$, the equations $B_g B'_g=n$ in \eqref{eq:fourier}, and the bound $\log|D_\chi|\le -(k-\bar{\lambda}_\chi)|b_{R_m}|+M\log R_m$. By \eqref{eq:gaps} and \eqref{eq:avg-max}, we have $\log|D_\chi|\to -\infty$ as $m\to\infty$ for every $\chi\neq 0$. Thus $D_0=1$ and $D_\chi\to 0$ for all $\chi\neq 0$, which gives $B_g\to 1$ and $B'_g=n/B_g\to n$ for every $g\in G$. Summing over $g\in G$ yields $\sum_{g\in G}B'_g\to n^2$. However, character orthogonality gives $\sum_{g\in G}B'_g=nD_0^{-1}=n$, contradicting $n\ge p^2>1$. This completes the proof.
\end{proof}

We next extend the prime-order circulant argument of \cite[Propositions~3.4 and~3.6]{CL} to $G=\Zz_p\times K$ with $p\ge 5$ and $p\nmid |K|$.

\begin{lem}\label{lem:primary-prime}
Let $p\ge 5$ be a prime and let $K$ be a finite abelian group with $p\nmid |K|$. Then no simple Cayley graph on $G=\Zz_p\times K$ admits uniform mixing.
\end{lem}

\begin{proof}
Assume by contradiction that a connected simple Cayley graph $\Cay(G,S)$ admits uniform mixing. Let $U\cong\Ff_p^\times$ be the subgroup of $\Gamma$ acting by multipliers on $\Zz_p$ and trivially on $K$. If $U$ acts trivially on $V$, then $\lambda_{j,\gamma}=\lambda_{1,\gamma}$ for all $j\in\Ff_p^\times$ and $\gamma\in\widehat{K}$. For $\eta=(1,0)$, the $(p-2)|K|$ terms in $C_\eta$ with $j\notin\{0,-1\}$ all equal $1$. Since $p\ge 5$, we have $(p-2)|K|>p|K|/2=n/2$, so $C_\eta$ cannot vanish on $(S^1)^r$.

We next assume that $U$ acts nontrivially on $V$, so $r\ge 2$. By Lemma~\ref{lem:factor}, the polynomials $\{C_\nu:\nu\neq 0\}$ share a common nonunit Laurent factor. Decompose $V=V^U\oplus W$ using the $U$-average, choose $\Lambda$ as in the proof of Lemma~\ref{lem:primary-moving}, let $F(X,Z',Y)$ be the monic polynomial from Proposition~\ref{prop:endpoint-gcd}, and set $Z'=(1,\dots,1)$. Then $P(X,Y)=F(X,1,Y)\in\Zz[Y^{\pm 1}][X]$ is monic of positive degree in $X$ with constant term $\pm Y^m$, and divides $\widetilde{C}_\nu(X,1,Y)$ for every $\nu\neq 0$. Multiplying the specialized monomials $D_{j,\gamma}$ by $X^{Dk}$, we set
\[
  d_{j,\gamma}=X^{b_{j,\gamma}}Y^{\beta_{j,\gamma}},~~\mbox{where}~~ b_{j,\gamma}=D\bar{\lambda}_{j,\gamma}~~(j\in\Ff_p,\,\gamma\in\widehat{K}).
\]
Here $\beta_{0,\gamma}=0$, while for $j\in\Ff_p^\times$ we have $b_{j,\gamma}=b_{1,\gamma}$ and $\beta_{j,\gamma}=\sigma_j(\beta_{1,\gamma})$.

Let $\overline{P}\in\Ff_p[Y^{\pm 1}][X]$ be the reduction of $P$ modulo $p$, put $\Ff=\overline{\Ff}_p$, and let $z$ be a root of $\overline{P}(X,Y)=0$ in an algebraic closure of $\Ff(Y)$. Since $\overline{P}(0,Y)=\pm Y^m\neq 0$, we have $z\neq 0$. We claim that $z\in\Ff^\times$. Suppose by contradiction that $z$ is transcendental over $\Ff$, and put $F_z=\Ff(Y,z)$. Because $p\nmid |K|$, the characters $\gamma\in\widehat{K}$ take values in $\Ff^\times$. For each $y\in K$, consider in the local ring $F_z[L]/((L-1)^p)$ the elements
\[
  A_y(L)=\sum_{j\in\Ff_p,\,\gamma\in\widehat{K}}d_{j,\gamma}(z,Y)\gamma(y)L^j
  ~~\mbox{and}~~
  A'_y(L)=\sum_{j\in\Ff_p,\,\gamma\in\widehat{K}}d_{j,\gamma}(z,Y)^{-1}\gamma(-y)L^{-j}.
\]
Since $L^p=1$ in $F_z[L]/((L-1)^p)$ and $\overline{P}(z,Y)=0$, we have $A_y(L)A'_y(L)=n=0$ in $F_z[L]/((L-1)^p)$. In the basis $1,L,\dots,L^{p-1}$, the coefficient of $L^0$ in $A_y(L)$ is $\sum_{\gamma\in\widehat{K}}z^{b_{0,\gamma}}\gamma(y)\in\Ff[z^{\pm 1}]$. By \eqref{eq:avg-max}, we have $b_{0,0}=Dk>b_{0,\gamma}$ for all $\gamma\neq 0$, so this polynomial in the transcendental element $z$ is nonzero. Likewise, the coefficient of $L^0$ in $A'_y(L)$ has unique lowest exponent $-Dk$ at $\gamma=0$ and is nonzero. Thus $A_y(L)$ and $A'_y(L)$ are nonzero zero-divisors in $F_z[L]/((L-1)^p)$, which forces $A_y(1)=A'_y(1)=0$ for all $y\in K$. By Fourier inversion on $K$, we obtain $\sum_{j\in\Ff_p}d_{j,\gamma}(z,Y)=\sum_{j\in\Ff_p}d_{j,\gamma}(z,Y)^{-1}=0$ for every $\gamma\in\widehat{K}$. Moving the $j=0$ term $z^{\pm b_{0,\gamma}}$ to the right-hand side and multiplying the two identities cancels $z$ and gives
\[
  \left(\sum_{j\in\Ff_p^\times}Y^{\beta_{j,\gamma}}\right)\left(\sum_{j\in\Ff_p^\times}Y^{-\beta_{j,\gamma}}\right)=1 ~~\mbox{in }\Ff[Y^{\pm 1}].
\]
Choose $\gamma\in\widehat{K}$ with $\beta_{1,\gamma}\neq 0$. The $U$-orbit of $\beta_{1,\gamma}$ has size $(p-1)/d_0\ge 2$, where the stabilizer order $d_0\mid (p-1)$ is nonzero in $\Ff$. Hence $\sum_{j\in\Ff_p^\times}Y^{\beta_{j,\gamma}}$ has at least two distinct monomials with coefficient $d_0\in\Ff^\times$ and cannot be a unit in $\Ff[Y^{\pm 1}]$, a contradiction.

Thus every root of $\overline{P}$ lies in $\Ff^\times$. Since $\overline{P}$ is monic, we have $\overline{P}\in\Ff_p[X]$. Choose a finite field $k_0$ containing all roots of $\overline{P}$ and all character values of $\widehat{K}$, and write $\overline{P}(X)=(X-c)^h Q(X)$ with $c\in k_0^\times$, $h\ge 1$, and $Q(c)\neq 0$. Following \cite[Remark~3.1]{CL}, let $\mathcal{O}$ be the ring of integers of the unramified extension of $\Qq_p$ with residue field $k_0$, lift $\widehat{K}$ to Teichm\"uller roots of unity in $\mathcal{O}^\times$, choose $\widetilde{Q}(X)\in\mathcal{O}[X]$ lifting $Q(X)$, and define $R=\bigl(\mathcal{O}[Y^{\pm 1}][X]/(P)\bigr)[\widetilde{Q}(X)^{-1}]$. By the Chinese remainder theorem modulo $p$, we have
\[
  R/pR \cong k_0[Y^{\pm 1}][X]/\bigl((X-c)^h\bigr) \cong k_0[Y^{\pm 1}][\epsilon]/(\epsilon^h),~~\mbox{with}~~ X\equiv c+\epsilon\pmod p.
\]
Here $p$ is a nonzerodivisor in $R$ and $X\in R^\times$. In $R$, the sums $\mathcal{A}_y=\sum_{j,\gamma}X^{b_{j,\gamma}}Y^{\beta_{j,\gamma}}\gamma(y)$ and $\mathcal{A}'_y=\sum_{j,\gamma}X^{-b_{j,\gamma}}Y^{-\beta_{j,\gamma}}\gamma(-y)$ satisfy $\mathcal{A}_y\mathcal{A}'_y=p|K|$. Let $f_y(Y)=\sum_{j,\gamma}c^{b_{j,\gamma}}Y^{\beta_{j,\gamma}}\gamma(y)\in k_0[Y^{\pm 1}]$ be the image of $\mathcal{A}_y$ modulo $(p,\epsilon)$. If $f_y(Y)\neq 0$, comparing lowest $\epsilon$-degrees shows that $\mathcal{A}_y\bmod p$ is a nonzerodivisor in $R/pR$. Then $(\mathcal{A}_y\bmod p)(\mathcal{A}'_y\bmod p)=0$ gives $\mathcal{A}'_y=p\mathcal{B}'_y$ for some $\mathcal{B}'_y\in R$. Cancelling $p$ from $\mathcal{A}_y(p\mathcal{B}'_y)=p|K|$ yields $\mathcal{A}_y\mathcal{B}'_y=|K|$ in $R$. Reducing modulo $(p,\epsilon)$, we see that $f_y(Y)$ divides $|K|\in k_0^\times$ and is a monomial unit in $k_0[Y^{\pm 1}]$. Since $f_y(Y)$ is $U$-invariant and $W^U=\{0\}$, any such monomial unit must be constant. Hence $f_y(Y)\in k_0$ for all $y\in K$. By Fourier inversion on $K$, for every $\gamma\in\widehat{K}$ the sum $c^{b_{0,\gamma}}+c^{b_{1,\gamma}}\sum_{j\in\Ff_p^\times}Y^{\beta_{j,\gamma}}$ lies in $k_0$. Choosing $\gamma$ with $\beta_{1,\gamma}\neq 0$ gives at least one nonzero exponent $\beta_{j,\gamma}$ with nonzero coefficient $c^{b_{1,\gamma}}d_0\in k_0^\times$, a contradiction.
\end{proof}

\subsection{Proof of Theorem \ref{thm:unique}}\label{subsec:proof-unique}

Part~(1) follows directly from Lemmas~\ref{lem:primary-fixed} and~\ref{lem:primary-moving} when $a\ge 2$, and from Lemma~\ref{lem:primary-prime} when $a=1$ and $p\ge 5$.

For part~(2), let $G=\prod_p G_p$ be the Sylow decomposition of $G$, with $E_p=\exp(G_p)$ and $E=\prod_p E_p$. If $G_p$ has at least two cyclic factors of maximum order $E_p$, then $|G_p|\ge E_p^2$, so $E_p^2/|G_p|\le 1$. If $G_p$ has a unique largest cyclic factor of order $E_p$, then part~(1) implies $E_p\in\{1,2,3,4\}$. Consequently, we have $E_2^2/|G_2|\le 4$, $E_3^2/|G_3|\le 3$, and $E_p^2/|G_p|\le 1$ for every prime $p\ge 5$. Multiplying these bounds over all primes gives $E^2\le 12n$.

Part~(3) follows by applying part~(1) directly to $G=\Zz_4\times\Zz_2^d$ ($p^a=4$), $G=\Zz_{2^a}\times\Zz_2^d$ ($2^a\ge 8$), $G=\Zz_{p^a}\times\Zz_p^d$ ($p$ odd, $p^a\ge 9$), and $G=\Zz_p\times\Zz_2^d$ ($p\ge 5$ prime, $a=1$). This completes the proof of Theorem~\ref{thm:unique}. \qed

\section{Proof of Theorem \ref{thm:square}}\label{sec:square}

To prove Theorem~\ref{thm:square}, the main task is to exclude connected nonintegral simple Cayley graphs on $\Ff_p^2$ for primes $p\ge 5$. We establish this in Subsection~\ref{subsec:plane} through three auxiliary lemmas and Proposition~\ref{prop:plane}, and then complete the proof of Theorem~\ref{thm:square} in Subsection~\ref{subsec:proof-square}.

\subsection{Auxiliary lemmas on the elementary abelian plane}\label{subsec:plane}

Throughout this subsection, let $p\ge 5$ be a prime and let $\Cay(\Ff_p^2,S)$ be a connected nonintegral simple Cayley graph of degree $k=|S|$. Fix $\omega=e^{2\pi i/p}$ and identify $\widehat{\Ff_p^2}$ with the dual space of linear forms $\chi$ on $\Ff_p^2$ via $g\mapsto\omega^{\chi(g)}$. Label the $p+1$ lines through $0$ in $\Ff_p^2$ by $1,\dots,p+1$. For $1\le i\le p+1$, set
\[
  s_i=\frac{|S\cap i|}{2}\in\left\{0,1,\dots,\frac{p-1}{2}\right\},\qquad T=\sum_{i=1}^{p+1}s_i=\frac{k}{2},\qquad d_i=T-s_i.
\]
Since $S$ generates $\Ff_p^2$, at least two lines intersect $S$, so $d_i>0$ for every $1\le i\le p+1$. For any nonzero character $\chi$ whose kernel is line $i$, averaging over $\Gamma=\Ff_p^\times$ gives
\[
  \bar{\lambda}_\chi=\frac{2ps_i-k}{p-1} ~~\mbox{and}~~ \lambda_\chi-k=-\frac{2p}{p-1}d_i+\mu_\chi,
  ~~\mbox{where}~~ \mu_\chi=\lambda_\chi-\bar{\lambda}_\chi.
\]
Put $\mu_0=0$. Since $\Cay(\Ff_p^2,S)$ is nonintegral, we have $r=\dim_\Qq V\ge 2$, and the lattice $L=\sum_{\chi\in\widehat{\Ff_p^2}}\Zz\mu_\chi$ has rank $r-1\ge 1$. Using $-2p/(p-1)$ together with a $\Zz$-basis of $L$ gives the normalized spectral monomials
\begin{equation}\label{eq:plane-D}
  D_0=1 ~~\mbox{and}~~ D_\chi=X^{d_i}Y^{\mu_\chi} ~~\mbox{when }\ker\chi=i.
\end{equation}
Suppose that $\{C_\eta(X,Y):\eta\neq 0\}$ share a common nonunit Laurent factor, and let $F(X,Y)\in\Zz[Y^{\pm 1}][X]$ be the monic greatest common divisor given by Proposition~\ref{prop:endpoint-gcd}. For every $u\in\Ff_p^\times$, we have $\sigma_u(\mu_\chi)=\mu_{u\chi}$ and $\ker(u\chi)=\ker\chi$, so the substitution $Y^h\mapsto Y^{\sigma_u(h)}$ permutes $\{C_\eta:\eta\neq 0\}$. By uniqueness of the monic greatest common divisor, $F(X,Y)$ is invariant under this $\Ff_p^\times$-action.

\begin{lem}\label{lem:plane-degen}
Under the assumptions above, if $\{C_\eta(X,Y):\eta\neq 0\}$ share a common nonunit Laurent factor, then at least three lines through $0$ intersect $S$, and $d_1,\dots,d_{p+1}$ are not all equal.
\end{lem}

\begin{proof}
Assume first by contradiction that $S$ intersects only two lines, which we choose as the coordinate axes of $\Ff_p^2$. Then $\Cay(\Ff_p^2,S)$ is a Cartesian product of two circulant graphs of prime order $p$, so $\lambda_{a,b}=\lambda_{a,0}+\lambda_{0,b}$ and $D_{a,b}=D_{a,0}D_{0,b}$. At any zero $(x,y)\in(\Cc^\times)^r$ of $F(X,Y)=0$, taking shifts along each axis shows that $f_1(a)=D_{a,0}(x,y)$ and $f_2(b)=D_{0,b}(x,y)$ satisfy $\widehat{f_c}(j)\widehat{(1/f_c)}(-j)=p$ for all $j\in\Zz_p$ and $c\in\{1,2\}$. By Lemma~\ref{lem:haagerup}, we obtain $|D_{u\chi}(x,y)/D_\chi(x,y)|\le M_p^2$ for all $\chi\in\widehat{\Ff_p^2}$ and $u\in\Ff_p^\times$. On the other hand, since $\Cay(\Ff_p^2,S)$ is nonintegral, there exist $\chi$ and $u\in\Ff_p^\times$ such that $\mu_{u\chi}\neq\mu_\chi$ while $\ker(u\chi)=\ker\chi$. Then $D_{u\chi}/D_\chi=Y^{\mu_{u\chi}-\mu_\chi}$ is a nonconstant monomial in $Y$. Choosing $y\in(\Cc^\times)^{r-1}$ with $|y^{\mu_{u\chi}-\mu_\chi}|>M_p^2$ and picking $x\in\Cc^\times$ with $F(x,y)=0$ by Proposition~\ref{prop:endpoint-gcd}, we reach a contradiction.

Assume next by contradiction that $d_1=\dots=d_{p+1}=d$. Put $W=X^d$. Then every cleared polynomial $\widetilde{C}_\eta$ ($\eta\neq 0$) becomes a quadratic in $W$:
\[
  W^2 Y^{\mu_\eta}+A_\eta(Y)W+Y^{-\mu_\eta},~~\mbox{where}~~ A_\eta(Y)=\sum_{\chi\neq 0,-\eta}Y^{\mu_{\chi+\eta}-\mu_\chi}.
\]
Because the graph is nonintegral, $\mu_\eta$ takes at least two distinct values on $\widehat{\Ff_p^2}\setminus\{0\}$. Eliminating $W^2$ between two such quadratics shows that any common root $W$ lies in $\Qq(Y)$. Moreover, both $W$ and $W^{-1}$ are integral over the integrally closed domain $\Qq[Y^{\pm 1}]$, so $W\in\Qq[Y^{\pm 1}]^\times$ is a rational scalar times a Laurent monomial in $Y$. Specializing $Y=(1,\dots,1)$ gives a rational root of $W^2+(p^2-2)W+1=0$. However, its discriminant $p^2(p^2-4)$ is not a square for $p\ge 5$, a contradiction.
\end{proof}

\begin{lem}\label{lem:plane-Y1}
Under the assumptions of Lemma~\ref{lem:plane-degen}, every root $z\in\Cc^\times$ of $F(X,1)=0$ is a simple root of $F(X,1)$, is a root of unity of multiplicative order $\ell=\ord(z)$ coprime to $p$, and satisfies
\begin{equation}\label{eq:plane-phases}
  \sum_{i=1}^{p+1}z^{d_i}=1 ~~\mbox{and}~~ \sum_{i=1}^{p+1}z^{s_i}=z^T.
\end{equation}
\end{lem}

\begin{proof}
Let $z\in\Cc^\times$ be a root of $F(X,1)=0$, and put $\xi_i=z^{d_i}$, $C=1-\sum_{i=1}^{p+1}\xi_i$, and $C'=1-\sum_{i=1}^{p+1}\xi_i^{-1}$. At $(X,Y)=(z,1)$, summing over punctured dual lines as in \eqref{eq:spread-walk} turns $B_g(z,1)B'_g(z,1)=p^2$ ($g\neq 0$) into
\begin{equation}\label{eq:plane-Y1}
  (C+p\xi_i)(C'+p\xi_i^{-1})=p^2 ~~\mbox{for all }1\le i\le p+1.
\end{equation}
Expanding \eqref{eq:plane-Y1} gives $pC'\xi_i^2+CC'\xi_i+pC=0$, so $C=0$ if and only if $C'=0$.

We first prove that $C=C'=0$. Assume by contradiction that $CC'\neq 0$. Then $\xi_1,\dots,\xi_{p+1}$ satisfy a fixed nonzero quadratic equation and take at most two values. By Lemma~\ref{lem:plane-degen}, $d_1,\dots,d_{p+1}$ are not all equal. If all $\xi_i$ take a single value $\xi$, then $z$ is a root of unity, $|\xi|=1$, and $|C+p\xi|=|1-\xi|=p\ge 5$, which is impossible. Hence $\xi_1,\dots,\xi_{p+1}$ take two distinct values. Replacing $z$ by $z^{-1}$ if needed, we assume $|z|\ge 1$. Write the two distinct values as $\xi=z^d$ and $\eta=z^e$ with $d<e$ and multiplicities $b+1\ge 1$ and $a+1\ge 1$, so $a+b=p-1$. By Vieta's formulas for $pC'Z^2+CC'Z+pC=0$, we have $\xi+\eta=-C/p$ and $\xi^{-1}+\eta^{-1}=-C'/p$, which rewrite as
\[
  a\xi+b\eta=-1=a\xi^{-1}+b\eta^{-1}.
\]
If $|z|=1$, then $a=0$ gives $(p-1)\eta=-1$ (impossible since $p\ge 5$), while $a,b\ge 1$ gives $|a-b|\le 1$ and hence $a=b=(p-1)/2$. Then $\xi+\eta=-2/(p-1)$ and $\eta=\bar{\xi}=\xi^{-1}$, so $z^{d+e}=1$ while $z^d+z^{-d}=-2/(p-1)\notin\Zz$, a contradiction. If $|z|=e^v>1$, then $d_i\in\{d,e\}$ for every $i$, and $a,b\ge 1$ (since $a=0$ forces $|\eta|=1$). Subtracting the conjugate of $\xi(a\xi^{-1}+b\eta^{-1}+1)=0$ from $\xi^{-1}(a\xi+b\eta+1)=0$ eliminates $a$ and gives $b(\eta/\xi-\overline{\xi/\eta})+(\xi^{-1}-\bar{\xi})=0$. Taking moduli yields $b\sinh((e-d)v)=\sinh(dv)$. On the other hand, $T=(b+1)(T-d)+(a+1)(T-e)$ and $T-e\ge 0$ give $d=b(T-d)+(a+1)(T-e)\ge b(e-d)$. By strict convexity of $\sinh$ on $(0,\infty)$, equality $b\sinh((e-d)v)=\sinh(dv)$ forces $b=1$, $T-e=0$, and $d=e-d$. Then $a+1=p-1$ lines have $s_i=T-e=0$, leaving only $2$ lines meeting $S$, contradicting Lemma~\ref{lem:plane-degen}.

Therefore, $C=C'=0$. Put $D=\max_i d_i\le T$. Since $\sum_{i=1}^{p+1}(D-d_i)=(p+1)D-pT\le D$, Lemma~\ref{lem:sinh}, the monicity of $F(X,1)$, and Kronecker's theorem show that $z$ is a root of unity satisfying \eqref{eq:plane-phases}.

We next show that $p\nmid\ell$. Assume by contradiction that $p\mid\ell$. Then $[\Qq(z):\Qq(z^p)]=p$ if $p^2\mid\ell$, and $[\Qq(z):\Qq(z^p)]=p-1$ if $p\parallel\ell$. In the second case, $\gcd(p,\ell/p)=1$ implies that $z^p$ has a unique $p$-th root $z_0\in\Qq(z^p)$, and the minimal polynomial of $z$ over $\Qq(z^p)$ is $\sum_{c=0}^{p-1}z_0^{p-1-c}X^c$, which has $p$ nonzero terms. Writing $T=qp+r_0$ with $0\le r_0<p$ and noting that $0\le s_i\le (p-1)/2<p$, the relation $\sum_{i=1}^{p+1}z^{s_i}-z^T=0$ becomes a polynomial equation in $z$ over $\Qq(z^p)$ of degree at most $p-1$ with at most $(p+1)/2+1=(p+3)/2<p$ nonzero terms. This polynomial cannot vanish identically: otherwise every $s_i$ would equal $r_0$, contradicting Lemma~\ref{lem:plane-degen}. A nonzero polynomial over $\Qq(z^p)$ of degree at most $p-1$ with fewer than $p$ terms cannot have $z$ as a root in either case, a contradiction. Thus $p\nmid\ell$.

Finally, write $\dot{f}=X\frac{df}{dX}$ at $(X,Y)=(z,1)$. We claim that $\dot{C}=-\sum_{i=1}^{p+1}d_i\xi_i\neq 0$. Indeed, if $\sum_{i=1}^{p+1}d_i\xi_i=0$, combining with $\sum_{i=1}^{p+1}\xi_i=1$ gives $\sum_{i=1}^{p+1}s_i\xi_i=T=\sum_{i=1}^{p+1}s_i$. Since $|\xi_i|=1$ and $s_i\ge 0$, we get $\xi_i=1$ on all $a_0$ lines with $s_i>0$, and $\xi_i=z^T$ on the remaining $p+1-a_0$ lines with $s_i=0$. Then $a_0+(p+1-a_0)z^T=1$ gives $(p+1-a_0)=|1-a_0|=a_0-1$, which is impossible because $p+2-2a_0$ is odd. Differentiating $(C+p\xi_i)(C'+p\xi_i^{-1})-p^2$ at $Y=1$ gives $p(\dot{C}\xi_i^{-1}+\dot{C}'\xi_i)$. If $z$ were a multiple root of $F(X,1)$, then $\dot{C}\xi_i^{-1}+\dot{C}'\xi_i=0$ for all $i$, so $\xi_i^2=-\dot{C}/\dot{C}'$ would be constant and $\xi_i\in\{\pm\xi_1\}$. Then $1=\sum_{i=1}^{p+1}\xi_i$ would be an even integer multiple of $\xi_1$, a contradiction. Hence $z$ is a simple root of $F(X,1)$.
\end{proof}

\begin{lem}\label{lem:plane-hensel}
Under the assumptions of Lemma~\ref{lem:plane-degen}, let $\mathcal{O}$ be the ring of integers of a finite unramified extension of $\Qq_p$ containing all roots of $F(X,1)$, with residue field $k_0\subseteq K=\overline{\Ff}_p$. For each root $z$ of $F(X,1)$, there is a unique $\Ff_p^\times$-invariant formal power series $X_z(Y)\in\mathcal{O}[[Y-1]]$ such that $X_z(1)=z$ and $F(X_z(Y),Y)=0$. Moreover, upon substituting $X=X_z(Y)$ into $D_\chi$ and reducing modulo $p$ to $\overline{D}_\chi\in K[[Y-1]]$, every Taylor coefficient $h:\widehat{\Ff_p^2}\to K$ of $\overline{D}_\chi$ is represented uniquely by a polynomial in $(\chi_1,\chi_2)$ over $K$ of total degree at most $p-1$.
\end{lem}

\begin{proof}
By Lemma~\ref{lem:plane-Y1}, every root $z$ of $F(X,1)$ is simple and has order coprime to $p$. Thus the roots of $F(X,1)$ remain distinct modulo $p$, and $F_X(z,1)\in\mathcal{O}^\times$. By Hensel's lemma in $\mathcal{O}[[Y-1]]$, there exists a unique power series $X_z(Y)\in\mathcal{O}[[Y-1]]$ with $X_z(1)=z$ and $F(X_z(Y),Y)=0$. Since $F(X,Y)$ is invariant under $Y^h\mapsto Y^{\sigma_u(h)}$ ($u\in\Ff_p^\times$), uniqueness implies that $X_z(Y)$ is $\Ff_p^\times$-invariant.

Substitute $X=X_z(Y)$ into $B_g$ and $B'_g$ inside the regular local ring $A=\mathcal{O}[\omega][[Y-1]]$. Because $A/(1-\omega)\cong k_0[[Y-1]]$ is an integral domain, $\pi=1-\omega$ is a prime element of the unique factorization domain $A$, and $p$ is an associate of $\pi^{p-1}$. From $B_g B'_g=p^2$, we have $B_g=u_g\pi^{a_g}$ with $u_g\in A^\times$. At $Y=1$, we have $B_0(1)=p$ and $B_g(1)=p\xi_i$ for $g\in i\setminus\{0\}$, so $a_g=p-1$ and $B_g/p\in A$ for all $g\in\Ff_p^2$. For any $g\neq 0$ and $a\in\Ff_p$, Fourier inversion along $\langle g\rangle$ gives
\[
  \sum_{\chi(g)=a}D_\chi=\sum_{j\in\Ff_p}\omega^{-ja}\frac{B_{jg}}{p}\equiv\sum_{j\in\Ff_p}\frac{B_{jg}}{p}\pmod\pi,
\]
which does not depend on $a$. Since $D_\chi\in\mathcal{O}[[Y-1]]$ and $\pi\mathcal{O}[\omega]\cap\mathcal{O}=p\mathcal{O}$, every Taylor coefficient $h:\widehat{\Ff_p^2}\to K$ of $\overline{D}_\chi$ has constant sum along all $p$ parallel lines $\chi(g)=a$ ($a\in\Ff_p$) for every $g\neq 0$. As $\sum_{a\in\Ff_p}a^j=0$ in $K$ for $0\le j\le p-2$, we obtain $\sum_\chi h(\chi)\chi(g)^j=0$ for all $g\in\Ff_p^2$ and $0\le j\le p-2$. Expanding $(g_1\chi_1+g_2\chi_2)^j$ shows that $h$ is orthogonal on $\Ff_p^2$ to all $p(p-1)/2$ monomials $\chi_1^c\chi_2^e$ of total degree $c+e\le p-2$. Every polynomial in $(\chi_1,\chi_2)$ of total degree at most $p-1$ also lies in this orthogonal complement, and the space of such polynomials has dimension $p(p+1)/2=p^2-p(p-1)/2$. Therefore, $h(\chi)$ is a polynomial of total degree at most $p-1$.
\end{proof}

\begin{prop}\label{prop:plane}
Let $p\ge 5$ be a prime. For every connected nonintegral simple Cayley graph $\Cay(\Ff_p^2,S)$, the Laurent polynomials $\{C_\eta(X,Y):\eta\neq 0\}$ share no common nonunit factor.
\end{prop}

\begin{proof}
Assume by contradiction that $\{C_\eta(X,Y):\eta\neq 0\}$ share a common nonunit factor, and apply Lemmas~\ref{lem:plane-degen}, \ref{lem:plane-Y1}, and~\ref{lem:plane-hensel}. Note that $L^{\Ff_p^\times}=\{0\}$. Let $q\ge 2$ be the largest order of an irreducible character of $\Ff_p^\times$ occurring in $L\otimes_\Zz\Cc$.

Suppose first that $q\ge 3$, and put $m=(p-1)/q$, so that $0<m<2m<p-1$. Since the cyclotomic polynomial $\Phi_q$ divides the characteristic polynomial of a generator of $\Ff_p^\times$ on $L$, there exists a nonzero additive homomorphism $v:L\to K$ such that $v(\sigma_u(h))=u^m v(h)$ for all $u\in\Ff_p^\times$. Put $\beta_\chi=v(\mu_\chi)$, which is not identically zero on $\widehat{\Ff_p^2}$. Apply the specialization
\[
  Y^h \longmapsto 1 + t\,v(h) + \frac{t^2}{2}\,v(h)^2 ~~\mbox{in }K[t]/(t^3)
\]
to $\overline{X}_z(Y)$. Under $u\in\Ff_p^\times$, replacing $Y^h$ by $Y^{\sigma_u(h)}$ sends $t$ to $u^m t$. Since $\overline{X}_z(Y)$ is $\Ff_p^\times$-invariant and $u^m,u^{2m}$ are nontrivial characters of $\Ff_p^\times$ (as $q\ge 3$), the coefficients of $t$ and $t^2$ in $\overline{X}_z(Y)$ vanish, so $\overline{X}_z(Y)$ specializes to $\bar{z}\in K^\times$ in $K[t]/(t^3)$. Because $F(X,1)\in\Zz[X]$, for each integer $j$ with $\gcd(j,\ell)=1$, the power $z^j$ is also a root of $F(X,1)$. By Lemma~\ref{lem:plane-hensel}, the $t$-coefficient of $\overline{D}_\chi$ at $z^j$ and twice the $t^2$-coefficient of $\overline{D}_\chi$ at $z$ are polynomials $P_j(\chi)$ and $R(\chi)$ over $K$ of total degree at most $p-1$. Since $\beta_{u\chi}=u^m\beta_\chi$ and $0<m<2m<p-1$, the polynomials $P_j$ and $R$ are homogeneous binary forms of degrees $m$ and $2m$, respectively. Fix a nonzero vector $v_i\in\widehat{\Ff_p^2}$ with $\ker v_i=i$ for each $1\le i\le p+1$, put $\beta_i=\beta_{v_i}$, and denote the reductions of $z$ and $\xi_i$ in $K^\times$ by the same symbols (which have the same multiplicative orders since $p\nmid\ell$). Then
\begin{equation}\label{eq:plane-forms}
  P_j(v_i)=\xi_i^j\beta_i ~~\mbox{and}~~ R(v_i)=\xi_i\beta_i^2 ~~\mbox{for all }1\le i\le p+1.
\end{equation}

Let $U=\{i:\beta_i\neq 0\}$. Since $P_1$ is nonzero of degree $m$, it vanishes on at most $m$ projective directions, so $|U|\ge p+1-m$. Notice that $\xi_i$ is not constant on $U$: otherwise the complex lifts $\xi_i$ would also agree on $U$, giving $|\sum_{i=1}^{p+1}\xi_i|\ge |U|-(p+1-|U|)\ge p+1-2m>1$ (as $q\ge 3$ and $p\ge 5$), contradicting \eqref{eq:plane-phases}. Next, for any $h\in 6\Zz_\ell$, choose $a\in\Zz_\ell$ such that $a,a+h\in\Zz_\ell^\times$ and set $r_h=P_{a+h}/P_a\in K(\chi_1,\chi_2)$. Indeed, for any $h,h'\in 6\Zz_\ell$, the Chinese remainder theorem provides $a\in\Zz_\ell$ such that $a,a+h,a+h+h'\in\Zz_\ell^\times$, because $h\equiv h'\equiv 0$ modulo any prime divisor $2$ or $3$ of $\ell$, and at most three residues are excluded modulo any prime divisor $r\ge 5$ of $\ell$. For two valid choices $a$ and $a'$, the forms $P_{a+h}P_{a'}$ and $P_a P_{a'+h}$ have degree $2m<p+1$ and agree on all $p+1$ projective directions by \eqref{eq:plane-forms}, so $r_h$ does not depend on $a$ and satisfies $r_h r_{h'}=r_{h+h'}$. Hence $r_h^\ell=r_0=1$ in $K(\chi_1,\chi_2)$, forcing $r_h\in K^\times$. In particular, $\xi_i^6=r_6\in K^\times$ on $U$. Then $P_1^3-r_6 P_{-1}^3$ has degree $3m\le p-1<p+1$ and vanishes on all $p+1$ directions, so $(P_1/P_{-1})^3=r_6$ and $P_1/P_{-1}=c\in K^\times$. Thus $\xi_i^2=c$ on $U$. If $q\ge 4$, then $4m\le p-1<p+1$, and $P_1^4-cR^2$ vanishes on all $p+1$ directions by \eqref{eq:plane-forms}. This forces $(P_1^2/R)^2=c$ and $P_1^2/R\in K^\times$, contradicting the fact that $P_1(v_i)^2/R(v_i)=\xi_i$ is nonconstant on $U$.

It remains to exclude $q\in\{2,3\}$. Here every character of $\Ff_p^\times$ appearing in $L\otimes_\Zz\Cc$ has order dividing $2$ or $3$. By Fourier inversion, on each punctured line $i\setminus\{0\}$ the $\{0,1\}$-valued indicator $u\mapsto\mathbf{1}_S(ug)$ ($u\in\Ff_p^\times$) is a sum of a function of period $2$ and a function of period $3$ along a generator of $\Ff_p^\times$. Since $\gcd(2,3)=1$, if both periodic parts were nonconstant, their sum would take at least three values, which is impossible. Thus $|S\cap i|\in\{0,\frac{p-1}{3},\frac{p-1}{2},\frac{2(p-1)}{3},p-1\}$ for each $i$. Writing $N=(p-1)/2$, we have $s_i=Nc_i/6$ with $c_i\in\{0,2,3,4,6\}$. Fix a complex $6$-th root $w$ of $z^N$. Since $p\ge 5$ and $p\nmid\ell$, the order of $w$ is coprime to $p$, and \eqref{eq:plane-phases} gives
\[
  \sum_{i=1}^{p+1}w^{c_i}=w^{\sum_{i=1}^{p+1}c_i} ~~\mbox{and}~~ \xi_i=w^{\sum_{j=1}^{p+1}c_j-c_i}.
\]
Notice that $\ord(w)$ cannot be $1$ (evaluating at $1$ gives $p+1\neq 1$) or a prime power $r_0^b$ (since $\Phi_{r_0^b}(1)=r_0\neq p$ cannot divide $p$), and the same holds for $w^d$ whenever $d\mid\gcd(c_1,\dots,c_{p+1})$.

When $q=2$, no character of order $3$ occurs, so $c_i=3e_i$ with $e_i\in\{0,1,2\}$. Then $\zeta=w^3$ satisfies $\sum_{i=1}^{p+1}\zeta^{e_i}=\zeta^{\sum e_i}$, and $\ord(\zeta)$ is neither $1$ nor a prime power, so $\ord(\zeta)\ge 6$. Applying a Galois automorphism sending $\zeta$ to $e^{2\pi i/\ord(\zeta)}$ and projecting onto the ray $e^{2\pi i/\ord(\zeta)}$ gives $|\sum_{i=1}^{p+1}\zeta^{e_i}|\ge (p+1)\cos(2\pi/\ord(\zeta))\ge (p+1)/2\ge 3>1$, a contradiction.

Finally, suppose that $q=3$, so $3\mid (p-1)$, $p\ge 7$, and $m=(p-1)/3\ge 2$. Since $\xi_i^2=c$ is constant and $\xi_i$ is nonconstant on $U$, the complex lifts $\xi_i$ take two opposite values $\pm\xi_0$ on $U$. Hence each $i\in U$ has some $i'\in U$ with $w^{c_{i'}-c_i}=-1$, so $\ord(w)=2L_0$ with $L_0\mid |c_{i'}-c_i|$. Because $\ord(w)$ is not a power of $2$, $L_0$ has an odd prime divisor. Among pairwise differences in $\{0,2,3,4,6\}$, only $3$ and $6$ have an odd prime divisor, and neither $2$ nor $4$ differs by $3$ or $6$ from any element of $\{0,2,3,4,6\}$. Thus $c_i\in\{0,3,6\}$ for all $i\in U$, so $U$ is disjoint from $J=\{i:c_i\in\{2,4\}\}$. Therefore, $1\le |J|\le p+1-|U|\le m$.

Define a $\Zz_{(p)}$-linear map $\Zz_{(p)}[\omega]\to\Ff_p$ by $\sum_{a=0}^{p-1}b_a\omega^a\mapsto\sum_{a=0}^{p-1}(b_a\bmod p)a^m$ (with $0^m=0$). Since $\sum_{a=0}^{p-1}a^m\equiv 0\pmod p$, this map is well defined on $\Zz_{(p)}[X]/(\Phi_p(X))$ and vanishes on $\Zz_{(p)}$. Restricting it to $L\subseteq\frac{1}{p-1}\Zz[\omega]$ gives an additive homomorphism $v_0:L\to\Ff_p\subseteq K$ satisfying $v_0(\sigma_u(h))=u^m v_0(h)$. Under $v_0$, we have $v_0(\mu_\chi)=v_0(\lambda_\chi)=M(\chi)$, where
\[
  M(\chi)=\sum_{s\in S}\chi(s)^m \in \Ff_p[\chi_1,\chi_2].
\]
Since $u\mapsto u^m$ has order $3$, its sum over $\Ff_p^\times$ and over any index-$2$ coset vanishes, so only lines $i\in J$ contribute to $M(\chi)$. For each $i\in J$ and $g_i\in i\setminus\{0\}$, the scalars $\{u\in\Ff_p^\times:ug_i\in S\}$ form one or two cosets of $\ker(u\mapsto u^m)$, whose $m$-th power sum in $K$ is nonzero. Because $1\le |J|\le m$, the pairwise nonproportional linear forms $\chi\mapsto\chi(g_i)$ ($i\in J$) have linearly independent $m$-th powers over $K$: after a linear change of coordinates, they normalize to $\chi_1+a_i\chi_2$ with distinct $a_i\in K$, whose first $|J|$ coefficients form an invertible Vandermonde matrix scaled by nonzero binomial coefficients $\binom{m}{c}$. Thus $M(\chi)\neq 0$ and $v_0\neq 0$. Repeating the $q\ge 3$ argument with $v=v_0$ yields a constant $c_0\in K^\times$ such that $\xi_i^2=c_0$ on $U_M=\{i:M(v_i)\neq 0\}$ and $P_1(v_i)=\xi_i M(v_i)$ for all $1\le i\le p+1$. Then $P_1^2-c_0 M^2$ has degree $2m<p+1$ and vanishes on all $p+1$ projective directions, so $P_1/M$ is constant, contradicting the nonconstancy of $\xi_i$ on $U_M$. This completes the proof.
\end{proof}

\subsection{Proof of Theorem \ref{thm:square}}\label{subsec:proof-square}

Every group $G$ of order $p^2$ is abelian and hence isomorphic to either $\Zz_{p^2}$ or $\Ff_p^2$. If $p=2$, then any connected simple Cayley graph on $G$ has $4$ vertices and degree $2$ or $3$, so it is isomorphic to $C_4$ or $K_4$. By Theorem~\ref{thm:srg}, both $C_4$ and $K_4$ admit uniform mixing if and only if $e^{4it}=-1$.

We next assume that $p$ is an odd prime. If $G\cong\Zz_{p^2}$, then $G$ is cyclic of prime-power order $p^2\ge 9>4$, so Theorem~\ref{thm:unique}(1) excludes uniform mixing. Suppose now that $G\cong\Ff_p^2$. When $p=3$, inverse closure $-S=S$ implies $\Ff_3^\times$-invariance, so every simple Cayley graph on $\Ff_3^2$ is integral. When $p\ge 5$, Lemma~\ref{lem:factor} and Proposition~\ref{prop:plane} show that no connected nonintegral simple Cayley graph on $\Ff_p^2$ admits uniform mixing.

It remains to consider connected integral simple Cayley graphs $\Cay(\Ff_p^2,S)$ for odd primes $p$. Since $uS=S$ for all $u\in\Ff_p^\times$, the set $S$ is a union of $m$ punctured lines through $0$, where $2\le m\le p+1$. If $m=p+1$, then $\Cay(\Ff_p^2,S)=K_{p^2}$, which does not admit uniform mixing because $p^2\ge 9>4$. If $2\le m\le p$, then \eqref{eq:spread-eigs} with $w_i\in\{0,1\}$ gives three distinct eigenvalues
\[
  k=m(p-1),\qquad r=p-m,\qquad s=-m.
\]
From $(A-rI_{p^2})(A-sI_{p^2})=\frac{(k-r)(k-s)}{p^2}J_{p^2}$, we see that $\Cay(\Ff_p^2,S)$ is a connected noncomplete strongly regular graph. By Theorem~\ref{thm:srg}, a strongly regular graph of odd order $p^2$ admits uniform mixing if and only if $p^2=9$ and $m=2$. Choosing the two lines meeting $S$ as coordinate axes of $\Ff_3^2$ gives $\Cay(\Ff_3^2,S)\cong K_3\mathbin{\square}K_3$, which mixes precisely when $e^{3it}$ is a primitive cube root of unity. This completes the proof of Theorem~\ref{thm:square}. \qed

\section{Conclusion}\label{sec:conclusion}

In this paper, we studied instantaneous uniform mixing on regular graphs and Cayley graphs with emphasis on the root-of-unity conjecture. We proved that every uniform mixing time $t$ is transcendental and that $e^{it}$ is an algebraic unit for every normal integral Cayley graph. We verified $t/\pi\in\Qq$ unconditionally for all regular bipartite graphs, all strongly regular graphs, and all nonnegative integer-weighted subgroup spreads of order $q^2$, while constructing signed integer-weighted spreads on $\Ff_5^2$ and $\Ff_3^2$ with integral spectra that mix at algebraic units of infinite order. Combining Schanuel's theorem with local cyclotomic and $p$-adic Fourier methods, we further classified all uniformly mixing simple Cayley graphs of prime-square order $p^2$ and ruled out uniform mixing on every finite abelian group whose Sylow $p$-subgroup has a unique largest cyclic factor of order $p^a>4$, obtaining the global exponent bound $E^2\le 12n$.

The signed spread examples in Theorem~\ref{thm:spread} show that spectral integrality and Galois symmetry alone do not preclude infinite-order mixing phases, so nonnegativity of the connection weights plays an essential role. Among unweighted Cayley graphs, the root-of-unity conjecture remains open for general cubelike graphs on $\Ff_2^d$ and for arbitrary integral abelian Cayley graphs whose primary cyclic factors of maximum order appear with multiplicity at least two. Developing combinatorial and $2$-adic methods for these remaining families is a natural direction for future work.

\section*{Acknowledgements}

The authors acknowledge the use of ChatGPT Pro 6.3 Astra as an AI-assisted research tool in exploring
mathematical ideas, developing proof strategies, reviewing arguments, and improving the exposition of
this manuscript. The authors have independently examined and verified the mathematical arguments
and take full responsibility for the correctness and integrity of the results presented in this paper.

\providecommand{\bysame}{\leavevmode\hbox to3em{\hrulefill}\thinspace}

\end{document}